\documentclass[11pt,oneside,reqno]{amsart}

\usepackage[a4paper,total={450pt,675pt}]{geometry}
\usepackage[T1]{fontenc}
\usepackage[utf8]{inputenc}
\usepackage{lmodern}
\usepackage[american]{babel}
\usepackage{amsmath,amssymb}
\usepackage[dvipsnames]{xcolor}
\usepackage{enumitem}
\definecolor{LinkColor}{HTML}{344F70}
\usepackage[
  colorlinks=true,
  linkcolor=LinkColor,
  citecolor=JungleGreen,
  urlcolor=NavyBlue,
  bookmarksnumbered=true,
  pdftitle={Rank-one filtered wrapped Floer homology with applications to the multiplicity of brake orbits},
  pdfauthor={Ruiliang Gao and Xiaorui Li}]{hyperref}

\makeatletter
\def\@tocline#1#2#3#4#5#6#7{\relax
  \ifnum #1>\c@tocdepth 
  \else
    \par \addpenalty\@secpenalty\addvspace{#2}%
    \begingroup \hyphenpenalty\@M
    \@ifempty{#4}{%
      \@tempdima\csname r@tocindent\number#1\endcsname\relax
    }{%
      \@tempdima#4\relax
    }%
    \parindent\z@ \leftskip#3\relax
    \advance\leftskip\@tempdima\relax
    \rightskip\@pnumwidth plus4em \parfillskip-\@pnumwidth
    #5\leavevmode\hskip-\@tempdima
      \ifcase #1
       \or\or \hskip 2em \or \hskip 2em \else \hskip 3em \fi%
      #6\nobreak\relax
    \dotfill\hbox to\@pnumwidth{\@tocpagenum{#7}}\par
    \nobreak
    \endgroup
  \fi}
\makeatother

\newcommand{\arxivref}[1]{%
  \href{https://arxiv.org/abs/#1}{arXiv:#1}}

\usepackage[fixlanguage]{babelbib}
\selectbiblanguage{american}
\setbibliographyfont{jtitle}{\textup}
\setbibliographyfont{journal}{\emph}
\renewcommand{\btxauthorcolon}{,}

\usepackage[capitalize,nameinlink]{cleveref}
\crefname{section}{Section}{Sections}
\Crefname{section}{Section}{Sections}
\crefname{subsection}{Section}{Sections}
\Crefname{subsection}{Section}{Sections}
\crefname{subsubsection}{Subsection}{Subsections}
\Crefname{subsubsection}{Subsection}{Subsections}
\crefname{appendix}{Appendix}{Appendices}
\Crefname{appendix}{Appendix}{Appendices}
\crefname{theorem}{Theorem}{Theorems}
\Crefname{theorem}{Theorem}{Theorems}
\crefname{lemma}{Lemma}{Lemmas}
\Crefname{lemma}{Lemma}{Lemmas}
\crefname{proposition}{Proposition}{Propositions}
\Crefname{proposition}{Proposition}{Propositions}
\crefname{corollary}{Corollary}{Corollaries}
\Crefname{corollary}{Corollary}{Corollaries}
\crefname{remark}{Remark}{Remarks}
\Crefname{remark}{Remark}{Remarks}
\crefname{definition}{Definition}{Definitions}
\Crefname{definition}{Definition}{Definitions}
\crefname{example}{Example}{Examples}
\Crefname{example}{Example}{Examples}
\crefname{mainresult}{Theorem}{Theorems}
\Crefname{mainresult}{Theorem}{Theorems}

\newtheorem{mainresult}{Theorem}

\newtheorem{theorem}{Theorem}[section]
\newtheorem{corollary}[theorem]{Corollary}
\newtheorem{lemma}[theorem]{Lemma}
\newtheorem{proposition}[theorem]{Proposition}
\theoremstyle{definition}
\newtheorem{remark}[theorem]{Remark}
\newtheorem{definition}[theorem]{Definition}
\newtheorem{example}[theorem]{Example}
\newtheorem*{conjecture}{Conjecture}
\numberwithin{equation}{section}

\newcommand{\R}{\mathbb R}
\newcommand{\C}{\mathbb C}
\newcommand{\Z}{\mathbb Z}
\newcommand{\F}{\mathbb F_2}
\newcommand{\HW}{\mathrm{HW}}
\newcommand{\HF}{\mathrm{HF}}
\newcommand{\RS}{\mathrm{RS}}
\newcommand{\Fix}{\operatorname{Fix}}
\newcommand{\A}{\mathcal A}
\newcommand{\loc}{\mathrm{loc}}
\newcommand{\step}[2]{\par\smallskip\noindent\textit{Step #1. #2.}\enspace}
\newcommand{\caseof}[2]{\par\smallskip\noindent\textit{Case #1. #2.}\enspace}

\allowdisplaybreaks[2]

\begin{document}
\begin{sloppypar}
\title[Rank-one filtered wrapped Floer homology]{Rank-one filtered wrapped Floer homology with applications to the multiplicity of brake orbits}

\author{Ruiliang Gao}
\address{
\noindent\textsc{Ruiliang Gao:}
\textnormal{\href{mailto:rlgao97@bnu.edu.cn}
{\texttt{rlgao97@bnu.edu.cn}}}\newline
Key Laboratory of Mathematics and Complex Systems
(Ministry of Education)\newline
School of Mathematical Sciences, Beijing Normal University, China}

\author{Xiaorui Li}
\address{
\noindent\textsc{Xiaorui Li:}
\textnormal{\href{mailto:lixiaorui@sdu.edu.cn}
{\texttt{lixiaorui@sdu.edu.cn}}}\newline
School of Mathematics, Shandong University, China}

\begin{abstract}
Let $W\subset\C^n$ be a star-shaped domain invariant under complex conjugation.
Under an index lower bound condition on Reeb chords
(which is satisfied when $W$ is strictly convex),
we prove that if there are finitely many prime Reeb chords,
the filtered wrapped Floer homology of its real Lagrangian disk
has rank one over $\F$ at every positive action cutoff.
The proof combines the common index jump theorem with a doubling Smith
inequality and an analysis of the variation of the Euler characteristic.
As an application, we show that a centrally symmetric real star-shaped domain
with real dynamically convex boundary carries at least $n$ prime brake orbits.
If, furthermore, all Reeb chords are nondegenerate, there are either exactly
$n$ or infinitely many prime brake orbits.
\end{abstract}



\makeatletter
\@namedef{subjclassname@2020}{\textnormal{2020}
    \textit{Mathematics Subject Classification}}
\makeatother

\maketitle
\vspace*{-24pt}
\begingroup
\hypersetup{linkcolor=NavyBlue}
\tableofcontents
\endgroup

\section{Introduction}\label{sec:main}
\subsection{Setup and background}
Let $W\subset\C^n$, $n\ge2$, be a smooth compact domain containing the origin in its interior. We say that $W$ is \emph{star-shaped} if its boundary $Y:=\partial W$ is transverse to the radial Liouville vector field
\[
 Z=\frac12\sum_{j=1}^n\left(x_j\frac{\partial}{\partial x_j}
                       +y_j\frac{\partial}{\partial y_j}\right).
\]
Put
\[
  \lambda_{\mathrm{std}}:=\tfrac12\textstyle\sum_j(x_j\,\mathrm{d}y_j-y_j\,\mathrm{d}x_j),
  \qquad \alpha:=\lambda_{\mathrm{std}}|_Y.
\]
Then $\alpha$ is a contact form on $Y$. We call $W$ \emph{real} if it is invariant under complex conjugation $\rho(z)=\bar z$. Throughout the paper we assume that $W$ is real and star-shaped unless stated otherwise.
Since $\rho^*\lambda_{\mathrm{std}}=-\lambda_{\mathrm{std}}$, the involution $\rho$ is anti-symplectic with respect to $\mathrm{d}\lambda_{\mathrm{std}}$. The real locus
\[
  L=\operatorname{Fix}(\rho|_W)=W\cap\R^n
\]
is an exact Lagrangian disk in $(W,\mathrm{d}\lambda_{\mathrm{std}})$, with $\lambda_{\mathrm{std}}|_L=0$, and its boundary
$\Lambda=\partial L=\operatorname{Fix}(\rho|_Y)$ is a Legendrian sphere in $(Y,\ker\alpha)$.
The Reeb vector field $R_\alpha$ is characterized by
$\alpha(R_\alpha)=1$ and $\iota_{R_\alpha}\mathrm{d}\alpha=0$.
Since $\rho^*\alpha=-\alpha$, its flow $\varphi_\alpha^t$ satisfies
$\rho\circ\varphi_\alpha^t=\varphi_\alpha^{-t}\circ\rho$.
A Reeb chord from $\Lambda$ to itself is a trajectory
$c:[0,T]\to Y$, $T>0$, satisfying
\[
 \dot c(t)=R_\alpha(c(t)),\qquad c(0),c(T)\in\Lambda.
\]
Its action is defined by $\A(c):=\int_c\alpha=T$.
We call the points where a Reeb trajectory meets the real Lagrangian
$L$ (equivalently, $\Lambda$ on $Y$) its \emph{real points}.
In particular, both endpoints of a Reeb chord are real points.
Since both endpoints are fixed by $\rho$,
the chord extends to a $2T$-periodic Reeb orbit by reflection:
\begin{equation}\label{eq:brake-double}
 c^2(t):=
 \begin{cases}
 c(t),&0\le t\le T,\\
 \rho(c(2T-t)),&T\le t\le 2T.
 \end{cases}
\end{equation}
The reflected segment solves the Reeb equation by reversibility and
matches the original segment smoothly by uniqueness of the flow.
The resulting periodic orbit satisfies
\[
 c^2(-t)=\rho(c^2(t)).
\]
It is called a \emph{brake orbit}. A periodic orbit is called
\emph{prime} if its period is its minimal positive period. Two prime brake orbits are geometrically identical if they have the same image, or equivalently differ by a time translation. Throughout the paper, prime brake orbits are counted up to this equivalence. A Reeb chord $c$ is called
\emph{prime} if its doubled closed orbit $c^2$ in \eqref{eq:brake-double} is prime,
or equivalently if $2\A(c)$ is the minimal positive period of the
underlying closed orbit. A prime brake orbit has exactly two real
points, which divide it into two prime Reeb chords.
\begin{remark}[The meaning of ``brake'']
On a regular star-shaped energy hypersurface of a reversible
Hamiltonian, the Reeb flow and the Hamiltonian flow have the same
oriented trajectories. In classical mechanics, with position and
momentum coordinates $(q,p)$, the involution is
$\rho(q,p)=(q,-p)$. For a Hamiltonian
\[
 H(q,p)=\frac12 p^{\mathsf T}M(q)^{-1}p+V(q),
\]
where $M(q)$ is positive definite, the real Lagrangian corresponds
to zero momentum. At the real points of a brake orbit, the velocity
vanishes and the motion reverses.
\end{remark}

The multiplicity problem for brake orbits goes back to Seifert
\cite{Seifert48}, who in 1948 conjectured the existence of at least
$n$ prime brake orbits on a prescribed energy level
of a natural mechanical system with $n$ degrees of freedom under
appropriate assumptions. Early multiplicity results were obtained under
various pinching conditions by van Groesen \cite{VanGroesen88},
Szulkin \cite{Szulkin89}, and Ambrosetti, Benci and Long \cite{ABL93}.
Using index iteration theory for symplectic paths with Lagrangian boundary conditions, Long, Zhang and Zhu \cite{LZZ06} and Liu and Zhang \cite{LZ,ZL13,ZL14} successively improved the lower bounds in the centrally symmetric convex case. A major breakthrough was achieved by Liu and Zhang \cite{LZEven}, who established the conjectured lower bound in this setting without nondegeneracy assumptions. For natural mechanical systems, Giamb{\`o}, Giannoni and Piccione \cite{GGP15,GGP20} developed a substantially different geometric approach based on orthogonal geodesic chords.

Interpreting brake orbits on star-shaped Hamiltonian energy hypersurfaces as brake orbits of the associated Reeb flows motivates the following contact version of Seifert's conjecture.

\begin{conjecture}[Reeb-flow version of the Seifert conjecture]
Let $W\subset\C^n$ be a smooth compact real star-shaped domain. Then the Reeb flow on $\partial W$ carries at least $n$ prime brake orbits.
\end{conjecture}

In the contact setting, Frauenfelder and Kang \cite{FK16} established
the two-or-infinity dichotomy for brake orbits on dynamically convex
real star-shaped hypersurfaces in $\C^2$. In higher dimensions,
Liu and Zhang \cite{LZ19} obtained multiplicity results under central
symmetry and dynamical convexity. Kim, Kim and Kwon \cite{KKK} introduced
equivariant wrapped Floer homology to investigate the multiplicity of
brake orbits on real contact manifolds and formulated multiplicity
results under real dynamical convexity and nondegeneracy assumptions.
More recently, Liu and Xie \cite{LiuXie} established multiplicity results for brake Reeb orbits on real prequantization bundles using Lagrangian Rabinowitz Floer homology. Their results cover in particular centrally symmetric real dynamically convex star-shaped hypersurfaces under strong nondegeneracy of the prime brake orbits.

\subsection{Main results}
\subsubsection{Rank-one filtered wrapped Floer homology}
Our main result concerns the constraints imposed by the finiteness of
prime brake orbits on the action filtration of wrapped Floer homology.
We are inspired by the work of \c{C}ineli, Ginzburg and G\"urel \cite{CGG},
who used rank-one filtered symplectic homology to make impressive
progress on the multiplicity problem for closed Reeb orbits.
Throughout the paper, $\F$ denotes the field with two elements.
We denote by $\HW_*^{<t}(W,L;\F)$ the wrapped Floer homology in the strict action sublevel, including the constant chords; see \cref{subsec:global-hw}.

Let $i_{L_j}(c)$, $j=0,1$, denote the Maslov-type indices of a Reeb chord $c$ associated with the Lagrangian boundary conditions determined by $L_j$; see \cref{sec:indices}.
We call the boundary $Y=\partial W$ \emph{$L_0$-dynamically convex} if
\[
 i_{L_0}(c)\ge1
\]
for every Reeb chord $c$ from $\Lambda$ to itself. Following \cite[Def.~4.4]{KKK}, we call $Y$ \emph{real dynamically convex} if
\[
 i_{L_0}(c),\ i_{L_1}(c)\ge1
\]
for every such chord $c$. By \cite[Thm.~4.5]{KKK}, strict convexity of $Y$ implies real dynamical convexity and hence $L_0$-dynamical convexity. By \cref{cor:brake-index-growth}, the $L_0$-dynamical convexity condition only needs to be checked on prime Reeb chords.

\begin{mainresult}\label{thm:one}
Let $W\subset\C^n$ be a real star-shaped domain and $L=W\cap\R^n$. Suppose that $\partial W$ is $L_0$-dynamically convex and carries finitely many prime brake orbits. Then, for every $0<t<\infty$,
\[
             \dim_{\F}\HW_*^{<t}(W,L;\F)=1 .
\]
(Throughout the paper, dimensions of graded groups without a specified degree denote total dimensions.)
\end{mainresult}

The rank-one property reveals a strong homological constraint on real hypersurfaces
with finitely many prime brake orbits. We expect this constraint to lead to further
rigidity results for their Reeb dynamics.

For a prime brake orbit $\gamma$ of minimal period $T_\gamma$, its $k$th iterate $\gamma^k$ is obtained by traversing $\gamma$ exactly $k$ times, with period $kT_\gamma$, for $k\ge1$. We consider such iterates up to time translation, retaining the iteration number. For either of its two prime Reeb chords $c$, denote by $c^k$ the iterated Reeb chord obtained by following the Reeb flow from $c(0)$ for time $kT_\gamma/2$. Thus each iterated brake orbit corresponds to two iterated Reeb chords, one starting at each real point of $\gamma$. The double of either chord represents $\gamma^k$ as a periodic orbit.

An isolated Reeb chord $c$ is called \emph{homologically visible over $\F$} (or simply \emph{visible}) if its local wrapped Floer homology is nonzero (see \cref{subsec:local-hw}). An iterated brake orbit is visible if at least one of its two corresponding Reeb chords is visible. A chord action is visible if it is the action of a visible Reeb chord.

\begin{corollary}\label[corollary]{lem:unique-visible}
Under the hypotheses of \cref{thm:one}, the following statements hold.
\begin{enumerate}[label=\textup{(\roman*)},nosep]
 \item The set of visible actions is unbounded.
 \item The map from homologically visible iterated brake orbits to visible chord actions,
 assigning to each orbit half its period, is a bijection.
 \item At each visible action, the sum of the local ranks of the two Reeb chords
 of its unique visible iterate equals two.
\end{enumerate}
\end{corollary}

The proof is given in \cref{sec:action-index}.
Although the corollary identifies visible iterates with visible actions,
the supports of the two graded local homology groups are not
determined by their total rank. Consequently, in general we have not
obtained the degree map of the type used for closed Reeb orbits
in \cite[Thm.~E(O1)]{CGG}. We discuss this difficulty in
\cref{subsec:closed-comparison}.

Nevertheless, the action-to-mean-index ratio identity in \cite[Thm.~E(O2)]{CGG} carries over to the brake-orbit setting. Let $x=\gamma^k$ be an iterated brake orbit and $c_p^k,c_q^k$ its two corresponding iterated Reeb chords. By \eqref{eq:companion-mean-index}, the two chords have the same mean $L_0$-index. We set
\[
 a_x:=\A(c_p^k)=\A(c_q^k),\qquad
 \Delta_x:=\widehat i_{L_0}(c_p^k)=\widehat i_{L_0}(c_q^k).
\]
By \eqref{eq:index-growth}, $L_0$-dynamical convexity implies $\Delta_x>0$.

\begin{proposition}[Common action-to-mean-index ratio]\label[proposition]{prop:visible-ratio}
Under the hypotheses of \cref{thm:one}, all homologically visible
brake orbits $x$, including iterates, have the same ratio $a_x/\Delta_x$.
In particular, there exists $\sigma>0$ such that
\[
 a_\gamma=\sigma\Delta_\gamma
\]
for every prime brake orbit $\gamma$ admitting a homologically visible iterate.
\end{proposition}

\subsubsection{Multiplicity under central symmetry}
Central symmetry ($W=-W$) is a common assumption in the study of the multiplicity of brake orbits; see, for example, \cite{LZZ06,LZEven,LiuXie}. In our setting, it allows us to overcome the difficulty described above by identifying the graded local homology groups of the two Reeb chords of a visible iterated brake orbit. To state our multiplicity result, we first recall the relevant nondegeneracy condition.

\begin{definition}[Nondegeneracy]\label[definition]{def:nondegeneracy}
A Reeb chord $c:[0,T]\to Y$ from $\Lambda$ to itself is called \emph{nondegenerate} if
\[
 \mathrm{d}(\varphi_\alpha^T)_{c(0)}(T_{c(0)}\Lambda)
 \pitchfork T_{c(T)}\Lambda
 \qquad\text{in }\ker\alpha_{c(T)},
\]
or, equivalently, if $\nu_{L_0}(c)=0$ in the notation of \cref{sec:indices}.
We call $\alpha$ \emph{$L_0$-nondegenerate} if every Reeb chord (not necessarily prime) is nondegenerate.
\end{definition}

\begin{mainresult}\label{thm:central-count}
Let $W\subset\C^n$ be a centrally symmetric real star-shaped domain with real dynamically convex boundary. Then the following statements hold.
\begin{enumerate}[label=\textup{(\roman*)}]
 \item $\partial W$ carries at least $n$ prime brake orbits.
 Moreover, if there are finitely many prime brake orbits, every prime with a
 homologically visible iterate satisfies $\gamma(t+T_\gamma/2)=-\gamma(t)$, where $T_\gamma$
 is its prime period. In fact, at least $n$ primes have a visible iterate in the finite case.
 \item If, in addition, $\alpha$ is $L_0$-nondegenerate, then $\partial W$ carries either exactly
 $n$ or infinitely many prime brake orbits.
 In the finite case every prime brake orbit $\gamma$ of period $T_\gamma$ satisfies
 $\gamma(t+T_\gamma/2)=-\gamma(t)$.
\end{enumerate}
\end{mainresult}

For centrally symmetric domains, \cref{thm:central-count}\textup{(i)} extends the multiplicity result of Liu--Zhang \cite{LZEven} from the strictly convex setting to the real dynamically convex setting.

By \cite[Prop.~4.3]{KKK}, nondegeneracy of the doubled closed Reeb orbit implies nondegeneracy of the corresponding Reeb chord. Consequently, if all closed Reeb orbits, including their iterates, are nondegenerate, then $\alpha$ is $L_0$-nondegenerate.
The multiplicity statement of \cref{thm:central-count}\textup{(ii)}
concerns prime brake orbits and imposes no finiteness or nondegeneracy
condition on non-brake closed Reeb orbits. In contrast, the $n$-or-infinity
theorem in \cite[Thm.~B]{CGG} concerns all prime closed Reeb orbits and
assumes nondegeneracy of the entire closed Reeb flow.
The two results address different settings, as illustrated by the following example.

\begin{example}\label[example]{ex:finite-brake-infinite-closed}
For every $n\geq3$, there exists a smooth strictly convex domain
$W\subset\C^n$, invariant under complex conjugation and central
symmetry, whose boundary is real dynamically convex and
$L_0$-nondegenerate, carrying exactly $n$ prime brake orbits
but infinitely many prime closed Reeb orbits.
See \cref{app:finite-brake-example} for the construction.

Such an example cannot occur for $n=2$. Indeed, by \cite[Thm.~2.5]{FK16}, the existence of a non-brake closed Reeb orbit on a dynamically convex real star-shaped hypersurface in $\C^2$ implies the existence of infinitely many prime brake orbits.
\end{example}

\subsubsection{The doubling Smith inequality}
In the proof of \cref{thm:one}, we establish the following Smith-type inequality to extend the rank-one property from a sequence of action cutoffs to all positive action cutoffs (see \cref{lem:prop}).

\begin{mainresult}[Doubling Smith inequality]\label{thm:global-smith}
Let $W\subset\C^n$ be a real star-shaped domain and $L=W\cap\R^n$.
For every $s>0$ such that neither $s$ nor $2s$ is a Reeb chord action,
\begin{equation}\label{eq:smith}
 \dim_{\F}\HW_*^{<s}(W,L;\F)\leq
 \dim_{\F}\HW_*^{<2s}(W,L;\F).
\end{equation}
\end{mainresult}

The theorem is a wrapped Floer analogue of the classical Smith inequality \cite{Bredon72}. Seidel--Smith \cite{SS} developed localization for invariant Lagrangian pairs. In fixed point Floer theory, Hendricks \cite{Hendricks17} established a doubling inequality under additional topological conditions, Seidel \cite{Seidel15} obtained a stronger comparison using the equivariant pair-of-pants product, and Shelukhin--Zhao \cite{ShelukhinZhao21} extended the theory to prime iterations and action windows. Equivariant Floer localization also plays a role in the proof of the Arnold--Givental conjecture by Bai--Shelukhin--Wang--Xu \cite{BSWX26}. We review the relevant Smith inequalities and prove \cref{thm:global-smith} in \cref{sec:smith}.

\subsection{Comparison with the closed-orbit case}\label{subsec:closed-comparison}
\subsubsection{Rank one and visible iterates}
\Cref{thm:one} is the brake-orbit counterpart of \cite[Thm.~C]{CGG}.
In the closed-orbit case, the Euler characteristic of filtered
symplectic homology is independent of the positive action cutoff
\cite[(2.3)]{CGG}. At the selected CIJT cutoffs, the filtered symplectic
homology is concentrated in degrees of the same parity as $n$, so its
rank is exactly $(-1)^n$ times its Euler characteristic.
However, the Euler characteristic of filtered wrapped Floer homology
may change when the cutoff crosses a Reeb chord action (as can be seen
by a direct calculation for irrational ellipsoids).
Instead of proving that the Euler characteristic is constant, we
determine its value at suitably chosen CIJT cutoffs. Using the graded
iteration formula of \cref{prop:local-admissible}, we compare the
changes in the Euler characteristic over corresponding action intervals.
Applying this comparison at cutoffs where the Euler characteristic
attains its global maximum and minimum yields that its value at the
selected CIJT cutoffs is one.

A further difference concerns the degree map. Over $\mathbb Q$,
the local equivariant symplectic homology of a visible closed orbit
in the setting of \cite[Cor.~D and Thm.~E]{CGG} has rank one in a
single degree, which defines the degree of the orbit. However, for a visible
iterated brake orbit $x=\gamma^k$, \cref{lem:unique-visible} gives
\[
 \dim_{\F}\HW_*^{\loc}(c_p^k;\F)
 +\dim_{\F}\HW_*^{\loc}(c_q^k;\F)=2,
\]
where $c_p^k$ and $c_q^k$ are the two corresponding iterated Reeb chords with different starting points $p$ and $q$. The rank pairs
$(1,1)$, $(2,0)$ and $(0,2)$ are formally allowed by this identity.
Even in the first case the two nonzero groups may lie in different
degrees. The odd-iteration reflection isomorphism
(\cref{lem:br-odd-reversal}) gives equality of the graded groups
for odd $k$, consistently with the equality of the support bounds in
\eqref{eq:odd-companions}, but does not give their equality for even $k$.
Thus, even with the rank-one property, we have not obtained a common local degree for every
visible iterated brake orbit or the corresponding action-ordered degree
bijection.

However, under central symmetry, the antipodal map exchanges the
two Reeb chords of each visible iterated brake orbit, forcing both local groups
to have rank one in the same degree. This makes the degree-map
argument available in \cref{sec:central-count}.

\subsubsection{The common action-to-mean-index ratio}
In the closed-orbit case, consecutive rationally visible action
values at sufficiently high action have the same action-to-mean-index
ratio. The iteration property of the equivariant local Euler
characteristic then transfers visibility to arbitrarily high odd
admissible iterates, extending the common ratio to all rationally
visible orbits \cite[Sec.~4.2, proof of Thm.~E(O2)]{CGG}.

In our setting, the local Euler characteristic of a visible Reeb chord
need not be nonzero, since its local homology may have rank two.
Moreover, a visible iterated brake orbit may have only one visible Reeb chord. We instead use the local doubling
Smith inequality and its parity assertion (\cref{lem:br-local-smith}).
The parity assertion, together with odd-iteration reflection, gives
the uniqueness of the visible iterated brake orbit at each visible
action in \cref{lem:unique-visible}. The rank inequality
then preserves the visibility of a Reeb chord under successive
doublings, allowing its ratio to be compared with the common ratio
at high action. See the proof of \cref{prop:visible-ratio}
in \cref{subsec:ratio-proof}.

\subsubsection{The Smith inequalities}
In fixed point Floer theory, the cyclic time translation of a periodic orbit defines the iteration action used in the Smith inequalities of Seidel and Shelukhin--Zhao \cite{Seidel15,ShelukhinZhao21}. The equivariant pair-of-pants construction exploits this cyclic symmetry and extends the comparison to prime iterations. In the chord setting, cyclic time translation does not in general preserve the Lagrangian endpoint conditions, so this construction does not directly apply.

We instead use time reversal combined with the anti-symplectic involution. Cutting a doubled Hamiltonian chord at its midpoint realizes this reflection as a symplectic involution on a product of two copies of the completion. This allows us to apply Seidel--Smith localization for Lagrangian intersection Floer homology, rather than the equivariant pair-of-pants product. The construction gives the doubling comparison in \cref{thm:global-smith}; see \cref{sec:smith}.

\subsection{Organization}
\cref{sec:indices} reviews Maslov-type indices with Lagrangian boundary conditions and establishes the iteration formulas and common index jump estimates used in this paper. \cref{sec:birth} develops the persistence-module approach to filtered wrapped Floer homology, studies local wrapped Floer homology, and establishes rank bounds at common index jumps.
\cref{sec:smith} proves the doubling Smith inequality. \cref{sec:euler} combines this inequality with the iteration properties of local Euler characteristics to prove the rank-one theorem. \cref{sec:action-index} establishes the local doubling inequality and derives consequences of rank one for visible brake orbits. \cref{sec:central-count} proves the multiplicity results under central symmetry. \cref{app:finite-brake-example} constructs examples with finitely many prime brake orbits but infinitely many prime closed Reeb orbits.

\section{Indices and iteration theory for brake orbits}\label{sec:indices}
\subsection{Maslov-type indices and iteration formulas}\label{subsec:index-conventions}
\subsubsection{Index conventions}
Consider the standard symplectic space $(\R^{2m},\omega_{\mathrm{std}})$ and fix a Lagrangian subspace $L$. For a symplectic path $\Phi:[0,T]\to\mathrm{Sp}(2m)$ with $\Phi(0)=\mathrm{Id}$, we consider three Maslov-type indices associated with the Lagrangian path $\Phi(t)L$:
\begin{itemize}
 \item the Cappell--Lee--Miller (CLM) index
 $\mu_{\mathrm{CLM}}(L,\Phi L)\in\Z$ \cite{CLM};
 \item the Robbin--Salamon (RS) index
 $\mu_{\RS}(\Phi L,L)\in\frac12\Z$ \cite{RS};
 \item the $L$-index $i_{L}(\Phi)\in\Z$ and $L$-nullity
 $\nu_{L}(\Phi)\in\mathbb{Z}_{\geq 0}$ of Liu--Zhang \cite{LZ}.
\end{itemize}

We first compare the CLM and RS indices through their crossing
formulas.
A time $t\in[0,T]$ is a crossing if $L\cap\Phi(t)L\ne\{0\}$. At each crossing, let $Q_t$ be the crossing form on $L\cap\Phi(t)L$; see \cite[Sec.~2]{RS}. A crossing is regular if $Q_t$ is nondegenerate. If all crossings are regular, the CLM and RS indices are given by the crossing formulas
\begin{align}
 \mu_{\mathrm{CLM}}(L,\Phi L)
 &=m^+(Q_0)+\sum_{0<t<T}\operatorname{sign}Q_t-m^-(Q_T),\label{eq:clm-crossing}\\
 \mu_{\RS}(\Phi L,L)
 &=\tfrac12\operatorname{sign}Q_0
   +\sum_{0<t<T}\operatorname{sign}Q_t
   +\tfrac12\operatorname{sign}Q_T.\label{eq:crossing-formulas}
\end{align}
Here $m^+$ and $m^-$ denote the positive and negative inertia indices,
respectively, and the sums are over interior crossings. For a path with regular crossings,
subtracting \eqref{eq:crossing-formulas} from \eqref{eq:clm-crossing} gives
\[
 \mu_{\mathrm{CLM}}(L,\Phi L)
 =\mu_{\RS}(\Phi L,L)
 +\frac{m-\dim(\Phi(T)L\cap L)}{2}.
\]
By homotopy invariance with fixed endpoints (introduced below), this identity also holds
for paths with nonregular crossings.
By the definition of Liu--Zhang \cite[Def.~2.6, (2.13)--(2.15)]{LZEven}, we have
\[
 i_{L}(\Phi)=\mu_{\mathrm{CLM}}(L,\Phi L)-m,
 \qquad
 \nu_{L}(\Phi)=\dim(\Phi(T)L\cap L).
\]
Combining the two relations gives
\begin{equation}\label{eq:rs-brake-index}
 i_{L}(\Phi)=
 \mu_{\RS}(\Phi L,L)-\frac{m+\nu_{L}(\Phi)}2.
\end{equation}

We collect some basic properties of these indices for later use; see \cite{CLM,RS,LZ,LZEven} for more details.

\begin{proposition}[Basic properties of the indices]\label[proposition]{prop:basic-indices}
Let $\Phi$ and $\Psi$ be symplectic paths starting at $\mathrm{Id}$. The following properties hold.
\begin{enumerate}[label=\textup{(I\arabic*)}]
 \item \hypertarget{idx:i1}{\textup{(Homotopy invariance)}} A homotopy with fixed endpoints preserves $i_L$ and $\nu_L$.
 \item \hypertarget{idx:i2}{\textup{(Direct-sum additivity)}} For paths in possibly different symplectic spaces,
 \[
 i_{L\oplus L'}(\Phi\oplus\Psi)=i_L(\Phi)+i_{L'}(\Psi),\qquad
 \nu_{L\oplus L'}(\Phi\oplus\Psi)=\nu_L(\Phi)+\nu_{L'}(\Psi).
 \]
 \item \hypertarget{idx:i3}{\textup{(Symplectic naturality)}} For a symplectic isomorphism $S$,
 \[
 i_{SL}(S\Phi S^{-1})=i_L(\Phi),\qquad
 \nu_{SL}(S\Phi S^{-1})=\nu_L(\Phi).
 \]
 \item \hypertarget{idx:i4}{\textup{(Inversion and anti-symplectic conjugation)}} If $N$ is anti-symplectic and preserves $L$, then
 \[
 \begin{aligned}
 i_L(\Phi^{-1})&=-i_L(\Phi)-\nu_L(\Phi)-m,\\
 i_L(N\Phi N^{-1})&=-i_L(\Phi)-\nu_L(\Phi)-m.
 \end{aligned}
 \]
 Both operations preserve $\nu_L$. In particular,
 \[
 i_L(N\Phi^{-1}N^{-1})=i_L(\Phi),\qquad
 \nu_L(N\Phi^{-1}N^{-1})=\nu_L(\Phi).
 \]
 \item \hypertarget{idx:i5}{\textup{(Graph-chart formula)}} Identify the standard symplectic space with $T^*L$ by a Lagrangian complement to $L$, using coordinates $(q,p)$ with $\omega=\sum_j\mathrm{d}p_j\wedge\mathrm{d}q_j$. For a continuous path of symmetric matrices $A(t)$, the graph-chart formula \cite[Sec.~2]{RS} asserts
 \begin{equation}\label{eq:graph-chart}
 \mu_{\RS}(\operatorname{Gr}(A(t)),L)
 =\frac{1}{2}\bigl(\operatorname{sign}A(0)-\operatorname{sign}A(T)\bigr).
 \end{equation}
 \item \hypertarget{idx:i6}{\textup{(Endpoint perturbation bounds)}} For a symplectic path $\Psi$ starting at $\mathrm{Id}$, sufficiently $C^0$-close to $\Phi$, with $\nu_L(\Psi)=0$,
 \[
 i_L(\Phi)\le i_L(\Psi)\le i_L(\Phi)+\nu_L(\Phi).
 \]
 \item \hypertarget{idx:i7}{\textup{(Loop property)}} If $\Phi(T)L=\Psi(T)L$, their index difference equals the Maslov index of the Lagrangian loop $(\Phi L)*\overline{\Psi L}$:
 \[
 \begin{aligned}
 i_L(\Phi)-i_L(\Psi)&=\mu_{\RS}((\Phi L)*\overline{\Psi L},L)\\
 &=\mu_{\mathrm{Maslov}}((\Phi L)*\overline{\Psi L})\in\mathbb Z.
 \end{aligned}
 \]
 Here $*$ denotes concatenation and the bar denotes time reversal. The difference is constant under a continuous deformation preserving equality of the two terminal Lagrangian subspaces.
\end{enumerate}
\end{proposition}
\begin{proof}
\hyperlink{idx:i1}{\textup{(I1)}}--\hyperlink{idx:i3}{\textup{(I3)}} follow directly from the corresponding properties of the RS index and \eqref{eq:rs-brake-index}. For inversion, naturality for pairs of Lagrangian paths and interchange of the two entries give $\mu_{\RS}(\Phi^{-1}L,L)=-\mu_{\RS}(\Phi L,L)$. Anti-symplectic conjugation reverses the sign of the crossing forms, and hence the RS index. Both operations preserve terminal intersection dimension, so \eqref{eq:rs-brake-index} gives the asserted identities.

For the perturbation bounds, choose a common Lagrangian complement to $L$ and $\Phi(T)L$. In this graph chart the terminal subspaces of $\Phi$ and $\Psi$ are represented by nearby symmetric forms. The paths are sufficiently close that joining their terminal subspaces by a short graph path gives a homotopy relative to the initial subspace, after appending this graph path to $\Phi L$. By \eqref{eq:graph-chart}, the change of RS index lies between $-\nu_L(\Phi)/2$ and $\nu_L(\Phi)/2$, since the signs of the nonzero eigenvalues persist. The terminal nullity of $\Psi$ is zero; hence \eqref{eq:rs-brake-index} gives the stated bounds.

For \hyperlink{idx:i7}{\textup{(I7)}}, the equality of the terminal Lagrangian subspaces implies that the correction terms in \eqref{eq:rs-brake-index} cancel. The assertion then follows from the loop property of the RS index and the homotopy invariance of the Maslov index; see \cite[Thms.~2.3--2.4]{RS}.
\end{proof}

In the applications below, we mainly use the standard complementary Lagrangian subspaces $L_0=\R^m\times\{0\}$ and $L_1=\{0\}\times\R^m$. We use the same notation in other symplectic dimensions when the ambient space is clear.

\subsubsection{Indices of Reeb chords}\label{subsubsec:chord-indices}
Let $c:[0,T]\to Y$ be a Reeb chord and put $\xi=\ker\alpha$. In this setting we take $m=n-1$. Choose a path in
$\Lambda$ from $c(T)$ to $c(0)$ and a capping half-disk in $Y$
whose boundary is the chord followed by this path. Such a capping
exists since $Y$ is diffeomorphic to $S^{2n-1}$ and $\Lambda$ is
connected. Trivialize the symplectic bundle $(\xi,\mathrm{d}\alpha)$
over the half-disk so that along its real boundary arc the tangent
subspaces $T\Lambda$ and the negative eigenspaces of $\mathrm{d}\rho|_\xi$
are identified with the fixed complementary Lagrangian subspaces
$L_0,L_1\subset\R^{2(n-1)}$, respectively. These subspaces are the positive
and negative eigenspaces of the anti-symplectic involution there.
The existence of an adapted trivialization follows from
\cite[Lem.~3.10]{FK16} by doubling the capping half-disk.
Writing $\tau_t:\xi_{c(t)}\to\R^{2(n-1)}$ for this trivialization along the
chord, the linearized Reeb flow restricted to the contact structure $\xi$ determines the symplectic path
\begin{equation}\label{eq:restricted-reeb-path}
 \Phi(t):=\tau_t\circ\mathrm{d}(\varphi_\alpha^t)_{c(0)}|_{\xi_{c(0)}}
                \circ\tau_0^{-1},\qquad \Phi(0)=\mathrm{Id}.
\end{equation}
We define the $L_j$-indices and nullities of $c$ by
\[
 i_{L_j}(c):=i_{L_j}(\Phi),\qquad
 \nu_{L_j}(c):=\nu_{L_j}(\Phi),\qquad j=0,1.
\]
In the notation of \cite[Def.~4.2]{KKK}, these indices are $i_{L_0}(c)=\mu_I(c)-(n-1)/2$ and $i_{L_1}(c)=\mu_{-I}(c)-(n-1)/2$, where $\mu_I$ and $\mu_{-I}$ denote their lower extensions at degenerate endpoints.
These indices are independent of the adapted trivialization and the
capping half-disk. Indeed, the difference of the Maslov indices is measured by the
first Chern number of the doubled capping sphere, which vanishes
since $c_1(\xi)=0$. See \cite[Lem.~3.10, Cor.~3.14 and Sec.~3.3]{FK16}
for the adapted capping construction and index independence.

Let $p,q$ be the real points of a prime brake orbit $\gamma$ of minimal period $T_\gamma$, and let $c_p,c_q$ be its prime Reeb chords starting at $p,q$, respectively. The two Reeb chords corresponding to $\gamma^k$ are $c_p^k,c_q^k$, both of action $kT_\gamma/2$. For odd $k$, they end at $q,p$, respectively; for even $k$, they end at their respective starting points.

\begin{definition}\label[definition]{def:reflected-companion}
For a Reeb chord $c:[0,T]\to Y$, we define its \emph{reflected chord} by
\[
 c^\vee(t):=\rho(c(T-t)).
\]
By contrast, we call the two Reeb chords obtained by following a brake orbit for half its period from its two distinct real points \emph{companion chords}.
\end{definition}

Reflection interchanges the companion chords for odd $k$ and fixes each of them individually for even $k$, i.e.,
\[
 \begin{aligned}
 (c_p^k)^\vee&=c_q^k,\qquad k\text{ odd},\\
 (c_p^k)^\vee&=c_p^k,\qquad k\text{ even}.
 \end{aligned}
\]
We now discuss the iteration behavior of the linearized paths. Let $c:[0,T]\to Y$ be a Reeb chord, with adapted capping
trivialization $\tau_t$ as above. Let
\[
 N:=\begin{pmatrix}\mathrm{Id}&0\\0&-\mathrm{Id}\end{pmatrix}
\]
be the standard anti-symplectic involution with eigenspaces
$L_0,L_1$ for eigenvalues $1,-1$, respectively.
Reflect the capping half-disk by $\rho$ and reverse its parametrization.
The adapted trivialization on the reflected chord is
\begin{equation}\label{eq:reflected-trivialization}
 \tau_t^\vee=N\circ\tau_{T-t}\circ
 \mathrm{d}\rho_{c^\vee(t)}|_{\xi_{c^\vee(t)}}.
\end{equation}
At each real endpoint, the adapted frame intertwines
$\mathrm{d}\rho|_\xi$ with $N$, so
$\tau_0^\vee=\tau_T$ and $\tau_T^\vee=\tau_0$.
Glue the original and reflected capping half-disks along their
common real boundary arc in $\Lambda$. Their adapted trivializations
agree along this arc, since they intertwine the real reflection
with $N$. The resulting disk caps the doubled chord, and its
boundary frame is periodic. For an even iterate, glue successive
copies of this disk along small boundary intervals at the common
real base point, taken constant there after reparametrization.
For an odd iterate, glue one additional original capping half-disk
along such an interval in its real boundary. The real boundary
condition is preserved in these gluings, and the frames agree on
the seams. Thus the resulting capping trivializations extend the
alternating original and reflected frames to all iterates.

By \eqref{eq:restricted-reeb-path}, $\Phi(T)$ is the symplectic
linear transformation obtained by linearizing the time-$T$ map of the Reeb
flow, restricting it to the contact structure, and expressing it
in the adapted endpoint frames. By reversibility of the Reeb flow, the restricted
linearized path of the reflected chord in the trivialization
\eqref{eq:reflected-trivialization} is
\begin{equation}\label{eq:companion-linearized-path}
 \Psi(t)=N\Phi(T-t)\Phi(T)^{-1}N.
\end{equation}
The (restricted) linearized return map of the doubled brake orbit $c^2$ is $P=\Psi(T)\Phi(T)=N\Phi(T)^{-1}N\Phi(T)$.
The extension $\widetilde\Phi$ of $\Phi$ along successive iterations is given by
\begin{equation}\label{eq:brake-path-iteration}
\begin{aligned}
 \widetilde\Phi(2jT+t)&=\Phi(t)P^j,\\
 \widetilde\Phi((2j+1)T+t)&=\Psi(t)\Phi(T)P^j,
 \qquad 0\le t\le T,\quad j\ge0.
\end{aligned}
\end{equation}
The restricted linearized path of $c^k$ is $\widetilde\Phi|_{[0,kT]}$.
This is the brake iteration of symplectic paths in the sense of
Liu--Zhang \cite[Def.~2.9]{LZEven}.

\subsubsection{Doubling and iteration formulas}
Let $c$ be a Reeb chord. Using the iteration-compatible paths in \eqref{eq:brake-path-iteration}, regard $c^2$ as a closed orbit and write $\mu_-(c^{2k})$ and $\nu(c^{2k})$ for the lower Conley--Zehnder index and nullity of its $k$th iterate, where $\nu(c^{2k})=\dim\ker(P^k-\mathrm{Id})$ and $P$ is the restricted linearized return map of $c^2$ in \eqref{eq:brake-path-iteration}. The doubling formulas of Liu--Zhang \cite[Prop.~4.2]{LZ} (see also \cite[Secs.~3.1--3.2]{LLZ}) give
\begin{equation}\label{eq:doubling-indices}
\begin{aligned}
 i_{L_0}(c^k)+i_{L_1}(c^k)&=\mu_-(c^{2k})-(n-1),\\
 \nu_{L_0}(c^k)+\nu_{L_1}(c^k)&=\nu(c^{2k}).
\end{aligned}
\end{equation}

The differences of the two boundary indices and of their nullities depend only on the parity of $k$. Namely, for $k,\ell\ge1$ with $k\equiv\ell\pmod 2$,
\begin{equation}\label{eq:parity-differences}
\begin{aligned}
 i_{L_0}(c^k)-i_{L_1}(c^k)&=i_{L_0}(c^\ell)-i_{L_1}(c^\ell),\\
 \nu_{L_0}(c^k)-\nu_{L_1}(c^k)&=\nu_{L_0}(c^\ell)-\nu_{L_1}(c^\ell).
\end{aligned}
\end{equation}
These identities follow from the Bott-type iteration formulas in \cite[Thms.~4.1--4.2]{LZ}. For $k\ge1$, let $\ell=1$ if $k$ is odd and $\ell=2$ if $k$ is even. Solving the sum and difference equations gives
\begin{equation}\label{eq:same-parity-iteration}
\begin{aligned}
 i_{L_j}(c^k)&=i_{L_j}(c^\ell)+\frac{\mu_-(c^{2k})-\mu_-(c^{2\ell})}2,\\
 \nu_{L_j}(c^k)&=\nu_{L_j}(c^\ell)+\frac{\nu(c^{2k})-\nu(c^{2\ell})}2,
 \qquad j=0,1.
\end{aligned}
\end{equation}

For a Reeb chord $c$, its mean $L_0$-index is
\[
 \widehat i_{L_0}(c)=\lim_{k\to\infty}\frac{i_{L_0}(c^k)}{k}
                    =\widehat i_{L_1}(c)
\]
see \cite[Def.~4.1, Props.~4.1 and~6.1]{LZ}.
Let $\Psi$ denote the restricted linearized symplectic path along $c^2$, with endpoint $P$. For an eigenvalue $\omega$ of $P$ on the unit circle, denote by $i_\omega(\Psi)$ Long's Maslov-type index with boundary parameter $\omega$; see \cite{Long02}. The positive and negative splitting numbers of $P$ at $\omega$ are
\[
 S_P^{\pm}(\omega):=\lim_{\epsilon\to0^+}\bigl(i_{\omega e^{\pm i\epsilon}}(\Psi)-i_\omega(\Psi)\bigr).
\]
They measure the one-sided changes of the index as the boundary parameter moves counterclockwise or clockwise from $\omega$, respectively, and depend only on $P$ \cite{LongZhu02}. In particular, $S_P^+(1)$ is the positive splitting number at $1$. Put
\[
 C(P):=\sum_{\theta\in(0,2\pi)}S_P^-(e^{i\theta}),
\]
where the sum is over the distinct unit eigenvalues of $P$ other than $1$. The precise periodic iteration formula \cite[Thm.~2.1]{LongZhu02} is
\begin{equation}\label{eq:periodic-iteration}
\begin{aligned}
 \mu_-(c^{2k})={}&k\bigl(\mu_-(c^2)+S_P^+(1)-C(P)\bigr)\\
 &+2\sum_{\theta\in(0,2\pi)}
       \left\lceil\frac{k\theta}{2\pi}\right\rceil S_P^-(e^{i\theta})
       -\bigl(S_P^+(1)+C(P)\bigr).
\end{aligned}
\end{equation}
Dividing by $k$ and using \eqref{eq:doubling-indices} and the bounded differences in \eqref{eq:parity-differences} yields
\begin{equation*}
 2\widehat i_{L_0}(c)=\mu_-(c^2)+S_P^+(1)-C(P)
       +\sum_{\theta\in(0,2\pi)}\frac{\theta}{\pi}S_P^-(e^{i\theta}).
\end{equation*}

\begin{example}[Two linear nondegeneracy conditions]
The converse of the implication from nondegeneracy of a doubled orbit to $L_0$-nondegeneracy of its chord does not hold at the level of transverse symplectic paths. Let $L_0=\R e_1$, $L_1=\R e_2$, and let the real reflection be
$N=\operatorname{diag}(1,-1)$. Take the half-period map $F$ given by
$Fe_1=e_1+e_2$ and $Fe_2=e_2$. Since $NF^{-1}N=F$, the endpoint after
$k$ half-periods from either real point is $F^k$. For every $k\ge1$,
$F^k L_0=\R(e_1+ke_2)$ is transverse to $L_0$, while the full return
$F^2$ fixes $e_2$. Thus at the linear level all chord iterates can be $L_0$-nondegenerate even when the doubled return is degenerate.
\end{example}

\subsubsection{Comparing indices of the two Reeb chords}\label{subsubsec:two-chord-indices}
Let $c_p,c_q$ be the two prime chords of a prime brake orbit,
based at its real points $p,q$, and let $T$ be their common length.
The prime brake orbit has period $2T$. By \cref{def:reflected-companion}, reflection interchanges the companion chords for odd $k$ and fixes each of them for even $k$. In the latter case the two closed
chords are instead related by a time shift of $T$ along the prime
brake orbit. Although the two linearized return maps are conjugate, the time
shift does not in general preserve the Lagrangian boundary conditions, i.e., $\mathrm{d}(\varphi_\alpha^T)_p(T_p\Lambda)\ne T_q\Lambda$ in general.
Hence it does not yield the equality of the corresponding
$L_j$-indices and nullities.

For odd $k$, let $\Phi$ be the restricted
linearized path of $c_p^k$. Applying
\eqref{eq:reflected-trivialization}--\eqref{eq:companion-linearized-path}
to this chord, the path of $c_q^k$ is $N\Phi(kT-t)\Phi(kT)^{-1}N$. This path is homotopic with fixed
endpoints to $N\Phi(t)^{-1}N$. By homotopy invariance and the inversion and anti-symplectic conjugation properties in \cref{prop:basic-indices}~\hyperlink{idx:i1}{\textup{(I1)}} and \hyperlink{idx:i4}{\textup{(I4)}}, we obtain
\begin{equation}\label{eq:odd-companions}
\begin{aligned}
 i_{L_j}(c_p^k)&=i_{L_j}(c_q^k),&
 \nu_{L_j}(c_p^k)&=\nu_{L_j}(c_q^k),
 \qquad j=0,1,\quad k\text{ odd}.
\end{aligned}
\end{equation}
For even $k\ge2$, the indices and nullities of the two Reeb chords
need not agree (see \cref{ex:even-companions}).
Nevertheless, the base-point invariance of the periodic index and
nullity, together with the doubling and Bott formulas
\eqref{eq:doubling-indices}--\eqref{eq:parity-differences} above, gives
\[
\begin{aligned}
 i_{L_j}(c_p^k)-i_{L_j}(c_q^k)
 &=i_{L_j}(c_p^2)-i_{L_j}(c_q^2),\\
 \nu_{L_j}(c_p^k)-\nu_{L_j}(c_q^k)
 &=\nu_{L_j}(c_p^2)-\nu_{L_j}(c_q^2),
 \qquad j=0,1,\quad k\text{ even}.
\end{aligned}
\]
Moreover, for either the indices or the nullities, the
difference for $L_0$ is the negative of that for $L_1$,
since the two based closed returns have the same periodic
index and nullity. In particular, dividing the index difference by $k$ and taking
the limit as $k\to\infty$ gives
\begin{equation}\label{eq:companion-mean-index}
 \widehat i_{L_j}(c_p)=\widehat i_{L_j}(c_q),\qquad j=0,1,
\end{equation}
even though their even iterates can have different indices and nullities.

\begin{example}[Different indices and nullities for even iterates]\label[example]{ex:even-companions}
Consider a transverse symplectic plane, with $L_0=\R e_1$,
$L_1=\R e_2$, and $N=\operatorname{diag}(1,-1)$. Let
\[
 R=\begin{pmatrix}0&-1\\1&0\end{pmatrix},
 \qquad
 S=\begin{pmatrix}1&0\\1&1\end{pmatrix}.
\]
Take the linearized path of the first prime chord to be a positive quarter rotation,
followed by the positive lower shear from $\mathrm{Id}$ to $S$.
Its endpoint is $U=SR$. By \eqref{eq:companion-linearized-path}, the path of its companion chord
has endpoint $G=NU^{-1}N=RS$ and is represented by the same shear
followed by the positive quarter rotation. Thus the doubled paths
based at the two real points have endpoints
\[
 GU=\begin{pmatrix}-1&2\\0&-1\end{pmatrix},
 \qquad
 UG=\begin{pmatrix}-1&0\\-2&-1\end{pmatrix}.
\]
For the first based path, the line $L_0$ is rotated through angle
$\pi$, with the intervening shears fixing the vertical line.
For the second based path, the line starts with a positive shear,
then rotates through angle $\pi$, and the final shear keeps the
resulting line strictly between angles $\pi$ and $3\pi/2$.
The CLM formula (or a small homotopy to the corresponding rotation
paths) therefore gives
\[
 i_{L_0}(c_p^2)=0,\quad \nu_{L_0}(c_p^2)=1,
 \qquad
 i_{L_0}(c_q^2)=1,\quad \nu_{L_0}(c_q^2)=0
\]
in this linear brake-path model. In particular, both the index and
the nullity can differ for the two even iterates.
\end{example}

\subsubsection{Index growth and mean $L_0$-index bounds}
Let $\widetilde{\mathrm{Sp}}(2n-2)$ denote the universal covering
group of $\mathrm{Sp}(2n-2)$. An element $P$ of this group is represented
by a symplectic path $P:[0,1]\to\mathrm{Sp}(2n-2)$ with $P(0)=\mathrm{Id}$,
up to homotopy with fixed endpoints. We use the same notation for the
path and its homotopy class. The product $PQ$ is represented by the
pointwise matrix product $P(t)Q(t)$. Up to homotopy with fixed endpoints,
this is the concatenation of $P$ with $t\mapsto P(1)Q(t)$, or equivalently
of $Q$ with $t\mapsto P(t)Q(1)$; see \cite[Rem.~3.1]{LiLiuWang25}.
The indices $i_{L_0}(P)$ and $\nu_{L_0}(P)$ of
\cref{subsec:index-conventions} are well defined on this group
by homotopy invariance.

\begin{lemma}[Concatenation inequalities]\label[lemma]{lem:concatenation-index}
For $P,Q\in\widetilde{\mathrm{Sp}}(2n-2)$,
\[
\begin{aligned}
 i_{L_0}(P)+i_{L_0}(Q)&\le i_{L_0}(PQ)\le i_{L_0}(P)+i_{L_0}(Q)+(n-1),\\
 i_{L_0}(PQ)+\nu_{L_0}(PQ)&\ge i_{L_0}(P)+\nu_{L_0}(P)+i_{L_0}(Q)+\nu_{L_0}(Q).
\end{aligned}
\]
\end{lemma}
\begin{proof}
Choose a common Lagrangian complement to the three Lagrangian subspaces
\[
 \Lambda_a=L_0,\qquad \Lambda_b=P(1)L_0,\qquad
 \Lambda_c=P(1)Q(1)L_0.
\]
Using the decomposition defined by $\Lambda_a$ and this complement,
identify the ambient space with $T^*\Lambda_a$ with the cotangent convention of \eqref{eq:graph-chart}. The three Lagrangian subspaces
are graphs of symmetric forms, which we write as
\[
 \Lambda_a=\operatorname{Gr}(0),\qquad
 \Lambda_b=\operatorname{Gr}(F),\qquad
 \Lambda_c=\operatorname{Gr}(F+G).
\]
Consider the two Lagrangian paths
\[
 \lambda_P(t)=P(t)L_0,\qquad
 \lambda_Q(t)=P(1)Q(t)L_0.
\]
By symplectic naturality (\cref{prop:basic-indices}~\hyperlink{idx:i3}{\textup{(I3)}}),
$i_{\Lambda_b}(P(1)QP(1)^{-1})=i_{L_0}(Q)$, or equivalently
$\mu_{\RS}(\lambda_Q,\Lambda_b)=\mu_{\RS}(QL_0,L_0)$, and
$\lambda_P*\lambda_Q$ represents the Lagrangian path of $PQ$.

Replace $\lambda_P$ and $\lambda_Q$, respectively, by the straight
graph paths
\[
 \alpha(t)=\operatorname{Gr}(tF),\qquad
 \beta(t)=\operatorname{Gr}(F+tG).
\]
These replacements need not be homotopies with fixed endpoints in
the full Lagrangian Grassmannian. Let $\ell_P=\lambda_P*\overline\alpha$
and $\ell_Q=\lambda_Q*\overline\beta$ be the resulting loops, where
the bar denotes time reversal of a path. For any fixed Lagrangian subspace
$L$, additivity and time reversal of the RS index give
\[
 \mu_{\RS}(\lambda_P,L)-\mu_{\RS}(\alpha,L)
   =\mu_{\RS}(\ell_P,L),\qquad
 \mu_{\RS}(\lambda_Q,L)-\mu_{\RS}(\beta,L)
   =\mu_{\RS}(\ell_Q,L).
\]
By the loop property in \cref{prop:basic-indices}~\hyperlink{idx:i7}{\textup{(I7)}}, these loop indices are independent of the reference Lagrangian subspace. More precisely, write
$a_P$ and $a_Q$ for these two loop indices. Then
\[
\begin{aligned}
 \mu_{\RS}(PL_0,L_0)
 &=\mu_{\RS}(\alpha,\Lambda_a)+a_P,\\
 \mu_{\RS}(QL_0,L_0)
 &=\mu_{\RS}(\beta,\Lambda_b)+a_Q,\\
 \mu_{\RS}(PQL_0,L_0)
 &=\mu_{\RS}(\alpha*\beta,\Lambda_a)+a_P+a_Q.
\end{aligned}
\]
Here $PQL_0$ denotes the path induced by the product in the
universal covering group. The concatenation $\alpha*\beta$ is
homotopic with fixed endpoints in the graph chart to
$t\mapsto\operatorname{Gr}(t(F+G))$, since the space of symmetric
forms is a vector space. The loop contributions therefore cancel
when the index of the concatenation is compared with the sum of
the two indices. The terminal nullities are unchanged by the
replacements, which preserve endpoints.

By \eqref{eq:rs-brake-index} and \eqref{eq:graph-chart}, the $L$-index $i_L$ and the sum $i_L+\nu_L$ for a straight graph path (with $L$ the reference Lagrangian subspace) with symmetric form difference $F$ are $m^-(F)-(n-1)$ and $-m^+(F)$, respectively. The same calculation applies to $\beta$ relative to $\Lambda_b$ by subtracting the fixed symmetric form $F$.
Thus it remains to compare the inertia indices of $F$, $G$ and $F+G$. Intersecting negative subspaces for $F$ and $G$ gives $m^-(F+G)\ge m^-(F)+m^-(G)-(n-1)$. Intersecting nonpositive subspaces gives $m^+(F+G)\le m^+(F)+m^+(G)$. Intersecting nonnegative subspaces likewise gives $m^-(F+G)\le m^-(F)+m^-(G)$. Together with cancellation of the loop contributions, these give the claimed inequalities, also for singular forms.

\end{proof}

\begin{corollary}[Index growth under brake iteration]\label[corollary]{cor:brake-index-growth}
If $i_{L_0}(c)\ge1$, then for every $k\ge1$,
\begin{equation}\label{eq:index-growth}
 \begin{aligned}
 i_{L_0}(c^{k+1})&\ge i_{L_0}(c^k)+1,\\
 i_{L_0}(c^{k+1})+\nu_{L_0}(c^{k+1})&\ge i_{L_0}(c^k)+\nu_{L_0}(c^k)+1.
\end{aligned}
\end{equation}
In particular, $\widehat i_{L_0}(c)>0$.
\end{corollary}
\begin{proof}
By \eqref{eq:brake-path-iteration}, the linearized paths $\Phi$ and $\Psi$ of the two prime chords occur alternately in the iteration of $c$.
For two consecutive paths $A,B$ starting at $\mathrm{Id}$,
the physical concatenation $A*(B(\cdot)A(1))$ is homotopic
with fixed endpoints to $B*(B(1)A(\cdot))$ (use the square
$(s,t)\mapsto B(s)A(t)$, after time normalization).
Consequently \cref{lem:concatenation-index} applies to the addition of each of these chord segments. By \eqref{eq:odd-companions},
$\Phi$ and $\Psi$ have equal $L_0$-indices and nullities.
Applying the two lower estimates of \cref{lem:concatenation-index}
and $i_{L_0}(c)\ge1$ gives \eqref{eq:index-growth}. Dividing
$i_{L_0}(c^k)\ge k i_{L_0}(c)$ by $k$ and taking the limit gives the
positivity of the mean $L_0$-index.
\end{proof}

\begin{remark}
The index growth inequalities \eqref{eq:index-growth} can also
be obtained by direct calculation from the precise iteration
formula \eqref{eq:periodic-iteration} together with the doubling
and parity identities \eqref{eq:doubling-indices} and
\eqref{eq:parity-differences}. The concatenation approach avoids
separate spectral estimates for odd and even iterates and also
gives the following mean $L_0$-index bounds.
\end{remark}

By \eqref{eq:brake-path-iteration}, for even $k$ the path of $c^k$ consists of full periods, so
$c^{kl}$ corresponds to the $l$-fold product of that path.
The following even-iteration estimate does not require any
index lower bound. \cref{lem:concatenation-index} gives
\[
\begin{aligned}
 &i_{L_0}(c^{kl})+\nu_{L_0}(c^{kl})
 \ge l\bigl(i_{L_0}(c^k)+\nu_{L_0}(c^k)\bigr),\\
 &i_{L_0}(c^{kl})\le l i_{L_0}(c^k)+(l-1)(n-1).
\end{aligned}
\]
Dividing by $l$ and taking the limit defining the mean $L_0$-index, using $\nu_{L_0}\le n-1$, yields
\begin{equation}\label{eq:even-index-bounds}
 k\widehat i_{L_0}(c)-(n-1)\le i_{L_0}(c^k)\le i_{L_0}(c^k)+\nu_{L_0}(c^k)\le k\widehat i_{L_0}(c).
\end{equation}

\subsection{Common index jumps for the $L_0$-indices}\label{subsec:cijt}
The Reeb chord spectrum is defined by
\[
 \mathcal S(\alpha,\Lambda):=\{\A(c):c\text{ is a Reeb chord from }\Lambda\text{ to itself}\}.
\]
Each prime brake orbit contributes two prime Reeb chords. Every positive chord is an iterate of one of them, since reflection on the prime orbit circle has exactly two fixed points. Under the finiteness hypothesis of \cref{thm:one}, we have
\[
 \mathcal S(\alpha,\Lambda)=\bigcup_{c\,\text{prime Reeb chord}}
 \{k\A(c): k\in\mathbb{N},\ k\ge1\},
\]
and all Reeb chords are isolated. There is at least one prime Reeb chord by \cref{cor:chord-existence}.

When the mean $L_0$-indices are positive, group the prime Reeb chords into \emph{clusters} as in \cite[Sec.~3.2]{CGG}. Write $c_{ij}$ for the $j$th chord in cluster $i$, $a_{ij}=\A(c_{ij})$ for its action, and $\Delta_{ij}=\widehat i_{L_0}(c_{ij})$ for its mean $L_0$-index. The labeling is characterized by
\[
       i=i'\quad\Longleftrightarrow\quad
       \frac{a_{ij}}{\Delta_{ij}}=\frac{a_{i'j'}}{\Delta_{i'j'}}.
\]
Every iterate belongs to the cluster of its prime chord, since both its action and its mean $L_0$-index scale by the iteration number.
Let $P_{ij}$ be the restricted linearized return map after one prime period based at $c_{ij}(0)$.

The common index jump theorem (CIJT) was established by Long--Zhu \cite{LongZhu02} for symplectic paths associated with closed orbits. Duan--Long--Wang \cite{DLW16} subsequently generalized it to the enhanced common index jump theorem. \c{C}ineli--Ginzburg--G\"urel \cite{CGG} added action matching and bounded gaps to the common index jump; see \cite{DLWZ26} for the equivalence of the index iteration identities. The brake-orbit version of the CIJT was established by Liu--Zhang \cite{LZ}.

We use the notation of Liu--Zhang \cite[Thm.~1.5]{LZ}, see also \cite[Thm.~3.4]{LLZ}. The even iteration number selected for $c_{ij}$ is $2m_{ijs}$, and $R_{is}$ is the common jump in the $L_0$-index for cluster $i$. Following the action matching of \c{C}ineli--Ginzburg--G\"urel \cite[Secs.~3.2 and~5]{CGG}, we choose one action cutoff $C_s$ for all clusters.

\begin{theorem}[Common index jump for the $L_0$-indices]\label{thm:jump}
Suppose that there are finitely many prime brake orbits and that all $\Delta_{ij}$ are positive. Fix $M\in\mathbb N$ and $0<\eta<\min(1,\min_{ij}a_{ij}/3)$. There exist regular cutoffs $C_s\to\infty$, even integers $R_{is}>0$, and positive integers $m_{ijs}$ with the following properties.

\par\smallskip\noindent\hypertarget{lc:mean}{\textup{(LC1)}} At the iterate $c_{ij}^{2m_{ijs}}$, the mean $L_0$-index satisfies
\begin{equation*}
  |2m_{ijs}\Delta_{ij}-R_{is}|<\eta/2 .
\end{equation*}
\par\smallskip\noindent\hypertarget{lc:adjacent}{\textup{(LC2)}} For $1\le l\le M$,
\begin{equation}\label{eq:forward}
\begin{aligned}
 &\nu_{L_0}(c_{ij}^{2m_{ijs}+l})=\nu_{L_0}(c_{ij}^l),\\
 &i_{L_0}(c_{ij}^{2m_{ijs}+l})=R_{is}+i_{L_0}(c_{ij}^l).
\end{aligned}
\end{equation}
\begin{equation}\label{eq:backward}
\begin{aligned}
 &\nu_{L_0}(c_{ij}^{2m_{ijs}-1})=\nu_{L_0}(c_{ij}),\\
 &i_{L_0}(c_{ij}^{2m_{ijs}-1})=R_{is}-i_{L_1}(c_{ij})-(n-1)-S^+_{P_{ij}}(1).
\end{aligned}
\end{equation}
\par\smallskip\noindent\hypertarget{lc:action}{\textup{(LC3)}} The common action window is $(C_s-\eta,C_s)$, and
\begin{equation*}
 \begin{aligned}
       C_s-\eta&<2m_{ijs}a_{ij}<C_s,\\
       k a_{ij}&<C_s-\eta  &&\forall\,1\le k<2m_{ijs},\\
       k a_{ij}&>C_s        &&\forall\,k>2m_{ijs}.
 \end{aligned}
\end{equation*}
\par\smallskip\noindent\hypertarget{lc:sequences}{\textup{(LC4)}} Each of the sequences $C_s$, $R_{is}$ and $m_{ijs}$ can be chosen strictly increasing with bounded successive gaps. Moreover, for any prescribed $D\in\mathbb N$, the sequences can be chosen with all the above properties so that every $R_{is}$ and $m_{ijs}$ is divisible by $D$.
\end{theorem}

We call the simultaneous choice $\{C_s,R_{is},m_{ijs}\}$ in \cref{thm:jump} a \emph{CIJT event}. The iterates selected at this event are $c_{ij}^{2m_{ijs}}$, one for each prime Reeb chord. By \hyperlink{lc:action}{\textup{(LC3)}}, the two prime Reeb chords of each prime brake orbit have the same selected iteration number, since they have the same action and the common action window has length less than that action. For cluster $i$, we call
\[
 [R_{is}-(n-1),R_{is}]\cap\mathbb Z
\]
the \emph{CIJT interval}.

\begin{proof}
Apply the common index jump theorem with action matching
\cite[Thm.~3.3]{CGG} to the doubled chords $c_{ij}^2$.
Their actions and mean Conley--Zehnder indices are $2a_{ij}$
and $2\Delta_{ij}$, respectively, so the clusters are unchanged.
Choose tolerance $\eta$ and require the periodic iteration numbers
and index shifts to be divisible by $4D$, where $D\in\mathbb N$
is prescribed. We may also require the iteration numbers to be
multiples of the orders of all root-of-unity eigenvalues of the
return maps. Write these iteration numbers as $K=2m_{ijs}$
and the shifts as $2R=2R_{is}$. By \cite[Props.~3--4]{DLWZ26},
the index iteration identities of \cite[Thm.~3.3]{CGG} agree
with those in \cite[Thm.~3.5]{DLW16}. Thus, for $c=c_{ij}$ and
$P=P_{ij}$, the same CIJT events satisfy
\begin{align*}
 &\nu(c^{2(K+l)})=\nu(c^{2l}),\qquad 1\le l\le M,\notag\\
 &\mu_-(c^{2(K+l)})=2R+\mu_-(c^{2l}),\qquad 1\le l\le M,\notag\\
 &\nu(c^{2(K-1)})=\nu(c^2),\notag\\
 &\mu_-(c^{2(K-1)})=2R-\mu_-(c^2)-2S_P^+(1).
\end{align*}
Since $K+l$ and $l$ have the same parity, \eqref{eq:doubling-indices}
and \eqref{eq:parity-differences} give the forward identities in
\hyperlink{lc:adjacent}{\textup{(LC2)}}. For $K-1$, using
\eqref{eq:same-parity-iteration} with $\ell=1$ and
$\mu_-(c^2)=i_{L_0}(c)+i_{L_1}(c)+n-1$, we obtain
\[
 i_{L_0}(c^{K-1})=R-i_{L_1}(c)-(n-1)-S_P^+(1),\qquad
 \nu_{L_0}(c^{K-1})=\nu_{L_0}(c).
\]
This gives the backward identities in \hyperlink{lc:adjacent}{\textup{(LC2)}}.

The mean-index estimate of \cite[Thm.~3.3]{CGG} gives
$|2K\Delta_{ij}-2R_{is}|<\eta$, which is
\hyperlink{lc:mean}{\textup{(LC1)}}. Taking $C_s$ to be half
the periodic action cutoff gives
$C_s-\eta/2<2m_{ijs}a_{ij}<C_s$. Since
$\eta<\min_{ij}a_{ij}/3$, this yields all the action inequalities
in \hyperlink{lc:action}{\textup{(LC3)}}.
Regularity of the periodic cutoff for the doubled-chord action
spectrum implies regularity of $C_s$ for the chord spectrum.
The strict increase and bounded successive gaps of the sequences,
together with the chosen divisibility, give
\hyperlink{lc:sequences}{\textup{(LC4)}}.
\end{proof}

Under $L_0$-dynamical convexity, the following corollary places the local grading intervals of the selected iterates inside the CIJT interval.

\begin{corollary}\label[corollary]{cor:jump-separation}
Assume $L_0$-dynamical convexity. For the sequences of \cref{thm:jump}, the local grading intervals satisfy
\begin{alignat}{2}
 &i_{L_0}(c_{ij}^k)+\nu_{L_0}(c_{ij}^k)\le R_{is}-1,
    &\qquad &\forall\,1\le k<2m_{ijs},\label{eq:sep-before}\\
 &i_{L_0}(c_{ij}^k)\ge R_{is}+1,
    &\qquad &\forall\,k>2m_{ijs},\label{eq:sep-after}
\end{alignat}
\begin{align}
 &R_{is}-(n-1)\le i_{L_0}(c_{ij}^{2m_{ijs}})\le
 i_{L_0}(c_{ij}^{2m_{ijs}})+\nu_{L_0}(c_{ij}^{2m_{ijs}})\le R_{is}.\label{eq:sep-selected}
\end{align}
\end{corollary}
\begin{proof}
Fix $s,i,j$, and write $c=c_{ij}$, $K=2m_{ijs}$ and $R=R_{is}$. By \eqref{eq:forward}, $i_{L_0}(c^{K+1})=R+i_{L_0}(c)\ge R+1$. Iterating \eqref{eq:index-growth} gives $i_{L_0}(c^k)\ge R+(k-K)$ for $k>K$. At $k=K$, \eqref{eq:even-index-bounds} and $|K\Delta_{ij}-R|<1$ from \hyperlink{lc:mean}{\textup{(LC1)}} give, by integrality,
\[
 R-(n-1)\le i_{L_0}(c^K)\le i_{L_0}(c^K)+\nu_{L_0}(c^K)\le R.
\] Applying \eqref{eq:index-growth} from $k$ to $K$ gives $i_{L_0}(c^k)+\nu_{L_0}(c^k)\le R-(K-k)$ for $k<K$.
\end{proof}

\section{Filtered wrapped Floer homology as a persistence module}\label{sec:birth}
\subsection{Wrapped Floer homology of a real Liouville domain}\label{subsec:global-hw}
Wrapped Floer theory was developed by Abouzaid--Seidel \cite{AS}. We briefly recall its homological formulation in the real Liouville setting of Kim--Kim--Kwon \cite[Secs.~2.1--2.2 and 3.3]{KKK}.

\subsubsection{Real Liouville domains and their completions}\label{subsubsec:real-liouville}
A \emph{real Liouville domain} $(W,\lambda,\rho)$ is a Liouville domain $(W,\lambda)$ equipped with an involution $\rho$ satisfying $\rho^*\lambda=-\lambda$. Write $Y=\partial W$ and $\alpha=\lambda|_Y$. If the real locus $L=\Fix\rho$ is nonempty, it is an exact Lagrangian submanifold with Legendrian boundary $\Lambda=L\cap Y$, and $\lambda|_L=0$. The Liouville completions are
\[
 \widehat W:=W\cup_Y([1,\infty)\times Y),\qquad
 \widehat L:=L\cup_\Lambda([1,\infty)\times\Lambda).
\]
We call $[1,\infty)\times Y$ the \emph{cylindrical end} of $\widehat W$, with radial coordinate $r$. On the cylindrical end the completed Liouville form is $\widehat\lambda=r\alpha$, and the involution extends by preserving $r$.

To define an integer grading for relatively contractible Hamiltonian chords (see \cref{subsubsec:grading}), we assume that the relative Maslov homomorphism (see \cite[Sec.~2.1.3]{KKK})
\[
 \mu_L:\pi_2(W,L)\longrightarrow\Z
\]
vanishes.

For instance, the real star-shaped domains considered in this paper fit into this framework with
\[
 \lambda=\lambda_{\mathrm{std}},
 \qquad \rho(z)=\bar z.
\]
In this case, both $W$ and its real locus $L$ are contractible. The homotopy exact sequence of the pair $(W,L)$ gives $\pi_2(W,L)=0$, and hence the relative Maslov homomorphism vanishes.

\subsubsection{Hamiltonian chords and the action filtration}\label{subsubsec:ham-chords}
We use autonomous \emph{admissible Hamiltonians} $H:\widehat W\to\R$ with the following properties:
\begin{itemize}
 \item $H$ is negative and sufficiently $C^2$-small on $W$, and $H|_L$ is a Morse function.
 \item On the cylindrical end, $H(r,y)=h(r)$, where there is a constant $r_{\max}>1$, depending on $H$ and close to $1$, such that
 \[
 h''(r)>0,\quad 1<r<r_{\max},\qquad
 h(r)=ar+b,\quad r\geq r_{\max},
 \]
 for constants $a>0$ and $b\in\R$. We choose $h'(1)>0$ sufficiently small that it is less than every positive Reeb chord length.
 \item The slope $a$ does not belong to the Reeb chord spectrum $\mathcal S(\alpha,\Lambda)$.
\end{itemize}
In our convention the Hamiltonian vector field is defined by $\iota_{X_H}\mathrm{d}\widehat\lambda=-\mathrm{d}H$. A Hamiltonian chord of $H$ is a path $x:[0,1]\to\widehat W$ satisfying
\[
 \dot x(t)=X_H(x(t)),\qquad x(0),x(1)\in\widehat L.
\]
For the following description of Hamiltonian chords, we choose the interior Hamiltonian to be of Morse type. Both choices of starting point of a prime brake orbit count separately in the chord complex. There are two types of Hamiltonian chords:
\begin{itemize}
 \item In the interior of $W$, we choose $H$ so that its Hamiltonian chords are the constant chords at the critical points of $H|_L$; see \cite[Sec.~5, proof of (5.15)]{AF09}.
 \item On the cylindrical end, we have
 \[
 X_H(r,y)=h'(r)R_\alpha(y),\qquad
 \phi_H^t(r,y)=(r,\varphi_\alpha^{t h'(r)}(y)),
 \]
 where $\varphi_\alpha^t$ denotes the Reeb flow. For a Reeb chord $c:[0,T]\to Y$ with $h'(1)<T<a$, there is a unique radius $r_c\in(1,r_{\max})$ with $h'(r_c)=T$. The corresponding Hamiltonian chord
 \[
 \widetilde c(t)=(r_c,c(Tt)),\qquad 0\le t\le1,
 \]
 is called the \emph{Hamiltonian lift} of $c$. Since $h'(r)=a$ for $r\geq r_{\max}$ and $a\notin\mathcal S(\alpha,\Lambda)$, all such chords lie in $1<r<r_{\max}$.
\end{itemize}
The Hamiltonian action (also for time-dependent Hamiltonians) is
\begin{equation}\label{eq:ham-action}
 \A_H(x):=\int_0^1\widehat\lambda(\dot x(t))\,\mathrm{d}t
                 -\int_0^1 H_t(x(t))\,\mathrm{d}t .
\end{equation}
For a constant chord at a critical point $p\in L$, its action is $-H(p)$. For a chord on the cylindrical end at radius $r$, its action is $rh'(r)-h(r)$. We can choose a cofinal family of admissible Hamiltonians such that $r_{\max}\to1$ and $H|_W\to0$. The Hamiltonian action of the lift of a given Reeb chord then converges to its Reeb chord action. Thus, for a sufficiently small interior Hamiltonian and a sufficiently thin transition region, the two types of chords can be separated by an action cutoff.

A Hamiltonian chord $x$ is called \emph{nondegenerate} if
\[
 \mathrm{d}\phi_H^1(T_{x(0)}\widehat L)\cap T_{x(1)}\widehat L=\{0\}.
\]
To define the Floer complex, we allow generic compactly supported, possibly time-dependent perturbations of $H$ preserving its behavior at infinity, so that the Hamiltonian chords are nondegenerate. For an action cutoff $\tau$, the filtered Floer complex $\mathrm{CF}_*^{<\tau}(H)$ is generated over $\F$ by the nondegenerate Hamiltonian chords with $\A_H(x)<\tau$, with the grading described in \cref{subsubsec:grading}. Its differential counts rigid Floer strips with boundary on $\widehat L$ and decreases the action. For example, with the forward convention in \eqref{eq:ham-action}, the negative gradient equation for the action has the form
\[
 \partial_s u-J_t(u)(\partial_t u-X_{H_t}(u))=0,
 \qquad u(s,0),u(s,1)\in\widehat L ,
\]
where the compatible almost complex structures are of contact type at infinity. Exactness excludes bubbling, and the cylindrical maximum principle and regular Floer data give the usual filtered complex and continuation maps, as in \cite[Sec.~2.1.4]{KKK}.
 The homology of this filtered complex is denoted by
\[
 \HF_*^{<\tau}(H):=H_*(\mathrm{CF}_*^{<\tau}(H),\partial).
\]

\begin{remark}[Conventions in \cite{KKK}]\label[remark]{rem:kkk-conventions}
For comparison, \cite[Secs.~2.1.2 and~2.1.4]{KKK} takes $\iota_{X_H}\mathrm{d}\widehat\lambda=\mathrm{d}H$ and uses the opposite sign for the Liouville integral in its action functional compared with \eqref{eq:ham-action}. Time reversal, with $H_t$ replaced by $H_{1-t}$ when necessary, identifies its chords with ours and preserves their action values. It also identifies the corresponding Floer complexes. For a nondegenerate Hamiltonian chord $x$ in our convention and its time reversal $\bar x$ in \cite[Def.~2.5]{KKK}, the homological gradings are related by
\[
 |\bar x|_{\mathrm{KKK}}=-\mu_{\mathrm{RS}}(\bar x)-\frac n2
 =\mu_{\mathrm{RS}}(x)-\frac n2=|x|.
\]
\end{remark}

\begin{remark}[Hamiltonian chords and Lagrangian intersections]\label[remark]{rem:ham-naturality}
Write $\phi_H^t$ for the Hamiltonian flow starting at the identity.
The endpoint map gives a bijection between Hamiltonian chords and
Lagrangian intersection points:
\[
 x\longmapsto x(1)\in\phi_H^1(\widehat L)\cap\widehat L.
\]
Indeed, the inverse sends an intersection point $p$ to
$x(t)=\phi_H^t((\phi_H^1)^{-1}(p))$. Under this correspondence, nondegenerate Hamiltonian chords correspond to transverse intersection points. For a Hamiltonian Floer strip
$u(s,t)$, set
\[
 g_t:=\phi_H^1\circ(\phi_H^t)^{-1},
 \qquad v(s,t):=g_t(u(s,t)).
\]
Since $\partial_t g_t=-\mathrm{d}g_t\,X_{H_t}$, the Floer equation becomes
\[
 \partial_s v-J'_t(v)\partial_t v=0,
 \qquad v(s,0)\in\phi_H^1(\widehat L),\quad
 v(s,1)\in\widehat L,
\]
where $J'_t=(g_t)_*J_t$. We use the convention that in $\HF(A,B)$ the boundary conditions at $t=0,1$ are $A,B$, respectively. This change of variables, called
\emph{Hamiltonian naturality}, identifies the strip moduli spaces
and hence the corresponding Floer complexes, with the grading
on the intersection complex transported from the Hamiltonian chords.
The same correspondence applies to local complexes at an isolated
chord and its terminal intersection point.
\end{remark}

\subsubsection{Grading of Hamiltonian chords}\label{subsubsec:grading}
A Hamiltonian chord is called \emph{relatively contractible} if it is homotopic to a constant path through paths with both endpoints on $\widehat L$. Equivalently, it admits a capping half-disk whose boundary consists of the chord and a path in $\widehat L$. Under the vanishing condition on the relative Maslov homomorphism imposed above, the integer grading is independent of the choice of capping; see \cite[Sec.~2.1.3]{KKK}. All Hamiltonian chords in our setting are relatively contractible by the topological properties established in \cref{subsubsec:real-liouville}.

Using a symplectic trivialization over a capping half-disk adapted to the Lagrangian boundary condition, we define the degree of a nondegenerate Hamiltonian chord $x$ by
\begin{equation}\label{eq:hamiltonian-grading}
 |x|:=\mu_{\mathrm{RS}}(x)-\frac n2=i_{L_0}(x),
\end{equation}
where $i_{L_0}(x)$ is the $L_0$-index of the linearized Hamiltonian path in this trivialization; see \cref{rem:kkk-conventions} and \eqref{eq:rs-brake-index} with $m=n$.

We now compute the degree of the Hamiltonian lift of a Reeb chord. Let $c:[0,T]\to Y$ be an isolated Reeb chord and $\widetilde c$ its Hamiltonian lift at radius $r_c$, with $h''(r_c)>0$. The calculation also applies on the Liouville collar at $r_c=1$. We use the capping convention of \cref{subsec:index-conventions}, together with the natural frame in the radial--Reeb plane. Since $\mathrm{d}\widehat\lambda
=\mathrm{d}r\wedge\alpha+r\mathrm{d}\alpha$, along the lift we
have the symplectically orthogonal splitting
\begin{equation}\label{eq:radial-contact-splitting}
 T_{\widetilde c(t)}\widehat W
 =\operatorname{span}\{\partial_r,R_\alpha\}
   \oplus\xi_{c(Tt)},\qquad \xi=\ker\alpha.
\end{equation}
At $t=0,1$ the real Lagrangian tangent space splits as
\[
 T_{\widetilde c(t)}\widehat L
 =\R\partial_r\oplus T_{c(Tt)}\Lambda.
\]
The differential of the radial Hamiltonian flow
$\phi_H^t(r,p)=(r,\varphi_\alpha^{t h'(r)}(p))$
preserves the splitting in \eqref{eq:radial-contact-splitting}.
Using the frame $(\partial_r,R_\alpha)$ and the induced symplectic
trivialization from \cref{subsec:index-conventions},
the linearized Hamiltonian path therefore decomposes as
\begin{equation}\label{eq:radial-contact-matrix}
 \begin{pmatrix}
 1&0\\ t h''(r_c)&1
 \end{pmatrix}
 \oplus\Phi(Tt),\qquad 0\le t\le1,
\end{equation}
where $\Phi$ is the restricted linearized path of $c$.
The first summand is the shear path. Relative to the radial line $\R\partial_r$, its only crossing is at $t=0$ and contributes $+1/2$ to the RS index. By \eqref{eq:rs-brake-index}, its $L_0$-index and nullity are both zero. Direct-sum additivity in \cref{prop:basic-indices}~\hyperlink{idx:i2}{\textup{(I2)}} therefore gives
\[
 i_{L_0}(\widetilde c)=i_{L_0}(c),\qquad
 \nu_{L_0}(\widetilde c)=\nu_{L_0}(c).
\]
Hence, if $c$ is nondegenerate, the degree of the corresponding generator is given by
\begin{equation}\label{eq:wrapped-grading}
 |\widetilde c|=i_{L_0}(\widetilde c)=i_{L_0}(c).
\end{equation}

\subsubsection{Filtered wrapped Floer homology}
A positive action cutoff is called regular if it lies outside the Reeb chord spectrum.
Taking the direct limit along monotone continuation maps for a cofinal family of admissible Hamiltonians, we define
\[
 \HW_*^{<\tau}(W,L;\F):=\varinjlim_H\HF_*^{<\tau}(H).
\]
For $\tau$ outside the Reeb chord spectrum, choosing an admissible Hamiltonian $H$ of slope $\tau$ as in \cref{subsubsec:ham-chords}, we have
\[
 \HW_*^{<\tau}(W,L;\F)\cong\HF_*(H).
\]
The inclusions of action sublevels induce maps
\[
 \HW_*^{<\tau}(W,L;\F)\longrightarrow\HW_*^{<\sigma}(W,L;\F),
 \qquad \tau\leq\sigma.
\]
At a spectral value $\tau\in\mathcal S(\alpha,\Lambda)$, the strict sublevel is obtained from below:
\[
 \HW_*^{<\tau}(W,L;\F)\cong
 \varinjlim_{\sigma\uparrow\tau}\HW_*^{<\sigma}(W,L;\F).
\]
Taking the direct limit along the inclusion maps as $\tau\to\infty$ gives wrapped Floer homology:
\[
 \HW_*(W,L;\F)=\varinjlim_{\tau\to\infty}\HW_*^{<\tau}(W,L;\F).
\]
By the description of Hamiltonian chords in \cref{subsubsec:ham-chords}, for $\tau>0$ smaller than the first positive Reeb chord action, a suitable admissible Hamiltonian has only constant chords in the action sublevel. For a sufficiently small Morse-type Hamiltonian, the Floer differential on these generators agrees with the relative Morse differential of $-H|_L$, with the grading shifted by $n$ as in the index calculation following \eqref{eq:local-graph-index}. Consequently,
\begin{equation}\label{eq:small-action-hw}
 \HW_*^{<\tau}(W,L;\F)\cong H_{*+n}(L,\partial L;\F).
\end{equation}
For a real star-shaped domain, this group is one-dimensional in degree zero.

The following consequence of \cite[Thm.~2.14]{KKK} will be used later.

\begin{proposition}[Uniform vanishing of inclusion maps]\label[proposition]{prop:uniform-shift}
Let $W\subset\C^n$ be a real star-shaped domain and $L=W\cap\R^n$ its real Lagrangian disk. There exists a constant $B_0>0$ such that for every $\tau>0$ the
map induced by inclusion
\[
 \HW_*^{<\tau}(W,L;\F)\longrightarrow\HW_*^{<\tau+B_0}(W,L;\F)
\]
is zero. In particular, $\HW_*(W,L;\F)=0$.
\end{proposition}
\begin{proof}
A compactly supported cutoff of a sufficiently large translation in
an imaginary direction displaces $Y=\partial W$ from $\widehat L$.
Choose $B_0$ larger than the resulting finite displacement energy.
The assertion follows from \cite[Thm.~2.14]{KKK}, with $\tau\in\mathcal S(\alpha,\Lambda)$
treated by taking direct limits from below.
The last assertion follows by passing to the direct limit.
\end{proof}

As an immediate consequence, we have the following well-known existence result for brake orbits on real star-shaped hypersurfaces.

\begin{corollary}\label[corollary]{cor:chord-existence}
The Reeb flow on $Y=\partial W$ carries at least one prime brake orbit.
\end{corollary}
\begin{proof}
If there were no positive Reeb chords, all inclusion maps between
positive cutoffs would be isomorphisms, since there would be no
positive chord actions. In particular the nonzero small-action class
would persist at every positive cutoff, contradicting
\cref{prop:uniform-shift}. A positive Reeb chord doubles
to a brake orbit, whose underlying prime orbit is also a brake orbit.
\end{proof}

\subsection{Local wrapped Floer homology of an isolated chord}\label{subsec:local-hw}

\subsubsection{Definition and basic properties}\label{subsubsec:local-definition}
Let $c:[0,T]\to Y$ be a Reeb chord from $\Lambda$ to itself, and write $p_-=c(0)$ and $p_+=c(T)$. We call $c$ \emph{isolated} if there exist a neighborhood $V_-\subset\Lambda$ of $p_-$ and $0<\delta<T$ such that
\[
 \{(v,s)\in V_-\times(T-\delta,T+\delta):\varphi_\alpha^s(v)\in\Lambda\}
 =\{(p_-,T)\}.
\]
Choose a neighborhood $U\subset Y$ of the image of $c$. Using the Liouville collar across $Y$, choose a radial Hamiltonian $H=h(r)$ on $[1-\varepsilon,1+\varepsilon]\times U$ satisfying
\[
 h'(1)=T,\qquad h''(r)>0.
\]
The corresponding Hamiltonian lift is given by
\[
 \widetilde c(t)=(1,c(Tt)),\qquad t\in[0,1].
\]
Write $z_-=(1,p_-)$ and $z_+=(1,p_+)$. Since
$\phi_H^t(r,v)=(r,\varphi_\alpha^{th'(r)}(v))$ and $h''(1)>0$,
shrinking $\varepsilon$ and $V_-$ if necessary, we obtain
\[
 \phi_H^1([1-\varepsilon,1+\varepsilon]\times V_-)\cap\widehat L
 =\{z_+\}.
\]
Indeed, the isolation condition forces $v=p_-$ and $h'(r)=T$, and the latter implies $r=1$. In particular, $z_+$ is an isolated intersection of the local Lagrangian
\[
 L_c:=\phi_H^1((1-\varepsilon,1+\varepsilon)\times V_-)
\]
with $\widehat L$.

Following the construction of local Lagrangian Floer homology in
\cite{Pozniak99} and \cite[Sec.~3]{Seidel99}, choose a sufficiently small neighborhood $B$ of $z_+$ with compact closure in a Darboux chart, such that the Lagrangian germs are defined near $\overline B$ and
$L_c\cap\widehat L\cap\overline B=\{z_+\}$. After a sufficiently small Hamiltonian perturbation of $L_c$ and a generic choice of compatible almost complex structures, the transverse intersection points with $\widehat L$ in $B$ generate a local Floer complex. Its differential counts rigid Floer strips contained in $B$. The homology of this complex is denoted by
$\HF_*^{\loc}(L_c,\widehat L;z_+;\F)$. We equip the local intersection Floer complex with the grading induced by the Hamiltonian lift via Hamiltonian naturality (\cref{rem:ham-naturality}). We define the \emph{local wrapped Floer homology} of $c$ by
\[
 \HW_*^{\loc}(c;\F):=\HF_*^{\loc}(L_c,\widehat L;z_+;\F).
\]

\begin{example}[Nondegenerate chord]\label[example]{ex:local-nondegenerate}
Let $c$ be a nondegenerate Reeb chord. By \cref{subsubsec:grading}, $z_+$ is a transverse intersection point of $L_c$ and $\widehat L$. The local Floer complex has a single generator
in degree $i_{L_0}(c)$ by \eqref{eq:wrapped-grading}, and zero differential. Hence
\[
 \HW_*^{\loc}(c;\F)=
 \begin{cases}
 \F,& *=i_{L_0}(c),\\
 0,& *\ne i_{L_0}(c).
 \end{cases}
\]
\end{example}

\begin{remark}
Alternatively, the local wrapped Floer homology of an isolated Reeb chord can be defined directly using the Hamiltonian chord model; see \cite[Sec.~4]{ML}. The two constructions agree by Hamiltonian naturality. We use the Lagrangian intersection model because it facilitates the generating-function computations in \cref{subsubsec:local-generating-functions}.
\end{remark}

We collect some basic properties of local wrapped Floer homology for later use.

\begin{proposition}[Basic properties of local wrapped Floer homology]\label[proposition]{prop:local-basic}
For an isolated Reeb chord $c$, the following properties hold:
\begin{itemize}
 \item \textup{(Well-definedness)} The local wrapped Floer homology
 $\HW_*^{\loc}(c;\F)$ is independent of the auxiliary choices.
 \item \textup{(Continuation invariance)} Let $\mathcal L_s$ ($s\in[0,1]$) be a smooth family of local Lagrangian germs obtained by Hamiltonian isotopies and let $z_s\in \mathcal L_s\cap\widehat L$ be a continuous family of intersections. Suppose there is a common neighborhood $B$ such that $\mathcal L_s\cap\widehat L\cap\overline B=\{z_s\}$ and $z_s\in B$ for every $s\in[0,1]$. Then local continuation gives an isomorphism
 \[
 \HF_*^{\loc}(\mathcal L_0,\widehat L;z_0;\F)
 \cong\HF_*^{\loc}(\mathcal L_1,\widehat L;z_1;\F),
 \]
 with gradings transported continuously along the family.
 \item \textup{(Grading support)} Let $\operatorname{supp}$ denote the set of degrees in which a graded group is nonzero. Then
 \begin{equation}\label{eq:local-support}
 \operatorname{supp}\HW_*^{\loc}(c;\F)
 \subset [i_{L_0}(c),\,i_{L_0}(c)+\nu_{L_0}(c)]\cap\Z .
 \end{equation}
\end{itemize}
\end{proposition}
\begin{proof}
Well-definedness of local intersection Floer homology follows from its construction in \cite{Pozniak99} and \cite[Sec.~3]{Seidel99}. Shrinking the isolating neighborhoods does not change the local germs, and two choices of radial Hamiltonian with positive second derivative can be joined by interpolation on a common collar, preserving the isolated lift and its grading. Continuation invariance follows by subdividing the compact parameter interval into finitely many subintervals on which local continuation applies, using the uniform isolation hypothesis.

By \cref{subsubsec:grading}, the $L_0$-index and nullity of the lift agree with those of $c$. By the endpoint perturbation bounds in \cref{prop:basic-indices}~\hyperlink{idx:i6}{\textup{(I6)}}, the degrees of nearby nondegenerate generators lie between $i_{L_0}(c)$ and $i_{L_0}(c)+\nu_{L_0}(c)$. Taking homology preserves these bounds.
\end{proof}

An isolated Reeb chord $c$ is called \emph{homologically visible} over $\F$ (or simply \emph{visible}) if $\HW_*^{\loc}(c;\F)\ne0$. Its local Euler characteristic is defined by
\[
 \chi(c;\F):=\sum_k(-1)^k\dim_{\F}\HW_k^{\loc}(c;\F).
\]
By \cref{ex:local-nondegenerate}, every nondegenerate Reeb chord $c$ is visible and satisfies $\chi(c;\F)=(-1)^{i_{L_0}(c)}$.

\begin{lemma}[Reflection invariance of local wrapped Floer homology]\label[lemma]{lem:br-odd-reversal}
Let $c:[0,T]\to Y$ be an isolated Reeb chord. Recall from
\cref{subsubsec:chord-indices} that its reflected chord is given by
$c^\vee(t)=\rho(c(T-t))$. Then there is a degree-preserving isomorphism
\[
 \HW_*^{\loc}(c;\F)\cong\HW_*^{\loc}(c^\vee;\F).
\]
In particular, for a prime brake orbit with two prime Reeb chords
$c_p$ and $c_q$, if their odd iterates are isolated, then
\[
 \HW_*^{\loc}(c_p^{2m+1};\F)
 \cong\HW_*^{\loc}(c_q^{2m+1};\F),\qquad m\ge0.
\]
\end{lemma}
\begin{proof}
Choose a regular Floer pair $(H_t,J_t)$ near $\widetilde c$, where $H_t$ is a sufficiently small generic perturbation of the radial Hamiltonian. Set $H'_t=H_{1-t}\circ\rho$ and
$J'_t=-\mathrm{d}\rho\circ J_{1-t}\circ \mathrm{d}\rho^{-1}$ near the lift of $c^\vee$, with
the almost complex structures evaluated at the corresponding points.
Since $\rho$ is anti-symplectic and preserves the real Lagrangian, the
maps on generators and strips are $y\mapsto y^\vee$ and
$u(s,t)\mapsto\rho(u(s,1-t))$. The reflection preserves chord nondegeneracy and conjugates the corresponding linearized Floer operators, so $(H'_t,J'_t)$ is also regular. These maps preserve the two $s$-limits and
identify the local chain complexes over $\F$.

The inversion and anti-symplectic conjugation properties in \cref{prop:basic-indices}~\hyperlink{idx:i4}{\textup{(I4)}} applied to the linearized Hamiltonian paths, as in the proof of \eqref{eq:odd-companions}, give equality of the $L_0$-indices of the paired generators. By \eqref{eq:hamiltonian-grading}, their degrees agree.
The underlying involution on the path space is the one in \cite[Sec.~3.3.1]{KKK}. By \cref{def:reflected-companion}, reflection interchanges the two odd chord iterates, namely $(c_p^{2m+1})^\vee=c_q^{2m+1}$. This proves the last assertion.
\end{proof}

For even iterates the half-period shift need not identify the local Lagrangian problems, as explained in \cref{subsubsec:two-chord-indices}. In particular, a degree-preserving isomorphism between the two local groups is not automatic.

\subsubsection{Computing local wrapped Floer homology via generating functions}\label{subsubsec:local-generating-functions}
In this subsection, we identify the local wrapped Floer homology of an isolated Reeb chord with the critical groups of a reduced generating function, up to a grading shift.

Fix an isolated Reeb chord $c$, and let $\widetilde c$ and $L_c$ be its Hamiltonian lift and the associated local Lagrangian constructed in \cref{subsubsec:local-definition}. Choose a common Lagrangian complement $N$ to $T_{z_+}\widehat L$ and
$T_{z_+}L_c$ in $T_{z_+}\widehat W$; such a complement always exists for
two Lagrangian subspaces of a symplectic vector space.
By Weinstein's Lagrangian neighborhood theorem \cite{Weinstein71},
choose local cotangent coordinates $(q,p)$ centered at $z_+$, with
symplectic form $\omega=\sum_j\mathrm{d}p_j\wedge\mathrm{d}q_j$,
in which $\widehat L$ is the zero section $O$ and $N$ is the vertical
tangent space at the origin. The latter condition can be achieved by
a linear symplectic change of coordinates preserving the zero section.
Since $T_{z_+}L_c$ is transverse to $N$, the base projection restricts to
a local diffeomorphism on $L_c$. As $L_c$ is Lagrangian, it is locally
the graph of a closed one-form, which is exact on a sufficiently
small ball. Thus
\[
 L_c=\mathrm{Gr}(\mathrm{d}F)
\]
locally for a \emph{generating function} $F$ on a neighborhood of $0$ in
$\R^n$, normalized by $F(0)=0$. The local intersection points of
$L_c$ and $O$ correspond to the critical points of $F$, so isolation
of $\widetilde c$ implies that $0$ is an isolated critical point.
Moreover,
\[
 \ker D^2F(0)\cong T_{z_+}L_c\cap T_{z_+}\widehat L.
\]
By the decomposition of the linearized Hamiltonian path in \eqref{eq:radial-contact-matrix}, we obtain
\[
 \dim\ker D^2F(0)=\nu_{L_0}(c).
\]

The Hamiltonian $K(q,p)=-F(q)$ on the local cotangent bundle generates the flow
\begin{equation}\label{eq:fiber-translation}
 \phi_K^t(q,p)=(q,p+t\,\mathrm{d}F(q)).
\end{equation}
In particular, $\phi_K^1(O)=L_c=\mathrm{Gr}(\mathrm{d}F)$ locally.
Fix $0<\varepsilon<1$. For $a\in[\varepsilon,1]$, consider the exact Lagrangian graph $\mathrm{Gr}(\mathrm{d}(aF))$. Its intersections with $O$ correspond to the critical points of $F$, independently of $a$. Choose a small ball containing no other critical point even in its closure. Over this parameter interval the origin is uniformly isolated. The graphs are the images of $O$ under the time-one flows of $aK$; their deformation is generated locally by fiber translations (see \eqref{eq:fiber-translation}). By the continuation argument in \cref{prop:local-basic}, this deformation preserves the local Floer groups graded by the paths $\phi_{aK}^t$.

Extend $F$ by a cutoff to a smooth function on a compact base, agreeing
with $F$ on a neighborhood of the isolating ball. Take $\varepsilon>0$
sufficiently small so that $\varepsilon F$ is $C^2$-small (using this
extension), and choose a sufficiently small Morse--Smale perturbation
$f$ of $\varepsilon F$ which is still $C^2$-small. The Floer--Morse correspondence for the exact graph $\mathrm{Gr}(\mathrm{d}f)$ and the zero section $O$
\cite[Thms.~2--3 and Sec.~5]{Floer} identifies the corresponding local
intersection Floer complex with the local Morse complex, up to a
constant grading shift: energy separation confines strips and gradient
trajectories between the local generators to the isolating neighborhood.

With the grading induced by $\phi_K^t$ and the grading convention \eqref{eq:hamiltonian-grading}, local continuation and invariance
of local Morse homology under positive scaling give
\begin{equation}\label{eq:local-floer-morse}
 \mathrm{HF}^{\loc}_{*-n}(\phi_K^1(O),O;0;\F)
 \cong \mathrm{HM}^{\loc}_*(\varepsilon F,0;\F)
 \cong \mathrm{HM}^{\loc}_*(F,0;\F).
\end{equation}

The Morse perturbation $f$ of $\varepsilon F$ can be realized by the Hamiltonian $-f(q)$, so the fiber-translation form of the flow and of its linearized symplectic paths is unchanged. The corresponding chords are nondegenerate because $f$ is Morse, and compatible regular Floer data are chosen as in the Floer--Morse correspondence. To determine the grading shift, we first compute the $L_0$-index of the linearized fiber translation for an arbitrary symmetric Hessian matrix $A$. Its symplectic path is $\begin{pmatrix}\mathrm{Id}&0\\ tA&\mathrm{Id}\end{pmatrix}$, with Lagrangian path $\operatorname{Gr}(tA)$ and terminal nullity $\dim\ker A$. By \eqref{eq:rs-brake-index} and \eqref{eq:graph-chart},
\begin{equation}\label{eq:local-graph-index}
 i_{L_0}\left(\begin{pmatrix}\mathrm{Id}&0\\ tA&\mathrm{Id}\end{pmatrix}\right)=-\frac{1}{2}\operatorname{sign}A-\frac{n+\dim\ker A}{2}=m^-(A)-n.
\end{equation}
For a nondegenerate critical point $z$ of $f$, taking $A=D^2f(z)$ and using the grading convention \eqref{eq:hamiltonian-grading} yields $|z|=m^-(A)-n$, as claimed.

A generating function $F$ with a degenerate critical point at the
origin can be further reduced. Put
$\nu=\nu_{L_0}(c)$. By the Gromoll--Meyer splitting lemma \cite{GM}, there are local
coordinates in which
\[
 F(v_-,v_+,w)=-|v_-|^2+|v_+|^2+G(w),
\]
where $\dim v_-=m^-(D^2F(0))$, $w\in\R^\nu$ and
$\mathrm{d}G(0)=0$, $D^2G(0)=0$. The origin is an isolated critical
point of $G$ because it is isolated for $F$. If $\nu=0$, the reduced function is defined on a point. We call $G$ the \emph{reduced generating function}.

For an isolated critical point $z$ of a smooth function $G$, write $C_j(G,z;\F)$ for its critical groups,
\[
 C_j(G,z;\F):=H_j(\{G\le G(z)\}\cap U,
             (\{G\le G(z)\}\cap U)\setminus\{z\};\F),
\]
where $U$ is a sufficiently small neighborhood. These groups identify with local Morse homology; for instance, see \cite[Sec.~3.1]{GG} and \cite{GGBeyond15}.

\begin{lemma}[Local generating-function model]\label[lemma]{lem:local-model}
Let $c$ be an isolated Reeb chord and $G$ a reduced generating function
constructed as above. Then
\[
 \HW^{\loc}_{*+i_{L_0}(c)}(c;\F)\cong C_*(G,0;\F).
\]
\end{lemma}
\begin{proof}
\step{1}{Compute the local wrapped Floer homology of $c$ using $K$}
By the definition in \cref{subsec:local-hw}, the local wrapped Floer homology of $c$ is the local intersection Floer homology for $L_c$ and $\widehat L$ at $z_+$. In the cotangent coordinates above, $L_c=\phi_K^1(O)$ and $\widehat L=O$. Thus the two local intersection problems coincide. Using the same regular Floer data and disregarding the gradings, their local Floer complexes are identical; independence of auxiliary choices follows from \cref{prop:local-basic}.
Ignoring the gradings, we obtain
\[
 \HW^{\loc}(c;\F)
 \cong \mathrm{HF}^{\loc}(\phi_K^1(O),O;0;\F).
\]

To compare the gradings, let $f$ be a sufficiently small Morse
perturbation of $F$ and put $F_s=(1-s)F+sf$, $s\in[0,1]$.
Append to both Hamiltonian paths the same local fiber
translation isotopy from $\mathrm{Gr}(\mathrm{d}F)$ to
$\mathrm{Gr}(\mathrm{d}F_s)$, as in \eqref{eq:fiber-translation}.
For each cotangent-bundle base coordinate $q$, the two
resulting trajectories end at $(q,\mathrm{d}F_s(q))$.
Denote their linearized symplectic paths by
$\Phi_{H,s}(t;q)$ and $\Phi_{K,s}(t;q)$, with time
reparametrized to $[0,1]$. Use the cotangent frame at the
common terminal point, identifying the tangent space of
the zero section with $L_0=\R^n\times\{0\}$. Extend the
capping trivialization of \cref{subsubsec:grading} for
the original path, with its terminal frame adapted to
the cotangent coordinates, continuously over the contractible
parameter domain $(s,q)$, and use the cotangent trivialization
for $K$. In particular the initial tangent spaces are identified
with $L_0$ and
\[
 \Phi_{H,s}(1;q)L_0=\Phi_{K,s}(1;q)L_0.
\]
By the loop property in \cref{prop:basic-indices}~\hyperlink{idx:i7}{\textup{(I7)}}, the index difference is constant along the parameter path $(s,q)=(r,rq_0)$, where $r\in[0,1]$ and $q_0$ is a critical point of $f$. Hence
\[
 i_{L_0}(\Phi_{H,1}(\cdot;q_0))-i_{L_0}(\Phi_{K,1}(\cdot;q_0))=i_{L_0}(\Phi_{H,0}(\cdot;0))-i_{L_0}(\Phi_{K,0}(\cdot;0))=\kappa.
\]
By \eqref{eq:hamiltonian-grading}, this is also the difference of the degrees at transverse intersections. Hence the isomorphism above becomes
\begin{equation}\label{eq:local-graded-comparison}
 \HW^{\loc}_{*+\kappa}(c;\F)
 \cong \mathrm{HF}^{\loc}_*(\phi_K^1(O),O;0;\F),
\end{equation}
where the right-hand side is graded using $\phi_K^t$.

Combining \eqref{eq:local-floer-morse} with \eqref{eq:local-graded-comparison} gives
\begin{equation}\label{eq:gf-local-shift}
 \HW^{\loc}_{*+\kappa-n}(c;\F)
 \cong \mathrm{HF}^{\loc}_{*-n}(\phi_K^1(O),O;0;\F)
 \cong \mathrm{HM}^{\loc}_*(F,0;\F).
\end{equation}

\step{2}{Determine the grading shift and reduce the critical groups}
We compute $\kappa$ using the unperturbed paths at the origin.
Write $A=D^2F(0)$. By \eqref{eq:local-graph-index},
\[
 i_{L_0}(\Phi_{K,0}(\cdot;0))=m^-(A)-n.
\]
For the original Hamiltonian lift, the index comparison in \cref{subsubsec:grading} gives
$i_{L_0}(\Phi_{H,0}(\cdot;0))=i_{L_0}(c)$.
Consequently,
$\kappa=i_{L_0}(c)+n-m^-(A)$.

For the
splitting of $F$ into its nondegenerate quadratic part and $G$ given
above, the shifting theorem of Gromoll--Meyer \cite{GM} gives
$C_{m^-(A)+j}(F,0;\F)\cong C_j(G,0;\F)$. Since
$\kappa-n+m^-(A)=i_{L_0}(c)$, \eqref{eq:gf-local-shift} becomes
\begin{equation*}
       \HW^{\loc}_{*+i_{L_0}(c)}(c;\F)
                    \cong C_*(G,0;\F).
\end{equation*}
\end{proof}

The following corollary follows immediately from the properties of critical groups.

\begin{corollary}\label[corollary]{lem:top}
For any isolated Reeb chord $c$,
\[
 \dim_{\F}\HW^{\loc}_{i_{L_0}(c)+\nu_{L_0}(c)}(c;\F)\le1 .
\]
Moreover, if this group is nonzero, then all other local degrees vanish.
\end{corollary}
\begin{proof}
By \cref{lem:local-model}, the highest local degree in \eqref{eq:local-support} identifies with the top critical group $C_{\nu_{L_0}(c)}(G,0;\F)$ of the reduced function on $\R^{\nu_{L_0}(c)}$. By \cite[Prop.~2.6(i)]{Maz}, it has rank at most one. If nonzero, the origin is a strict local maximum of $G$, and all other critical groups vanish. For $\nu_{L_0}(c)=0$ the reduced space is a point, so the conclusion also holds.
\end{proof}

\subsubsection{Local wrapped Floer homology under admissible iterations}\label{subsubsec:local-admissible}
A positive integer $k$ is called \emph{admissible} for a symplectic matrix $P$ if an eigenvalue $z$ of $P$ satisfies $z^k=1$ only if $z=1$. For a Reeb chord $c$, the iteration $c^k$ is called admissible if $k$ is admissible for the restricted linearized return map of the doubled orbit $c^2$.

Inspired by the iteration argument of Shub and Sullivan \cite[Lem.~1]{ShubSullivan}, we relate the normal displacement of the iterated Lagrangian submanifold from the real Lagrangian to that of the original one. This relation allows us to establish the isolation of admissible iterates and study the iteration behavior of local wrapped Floer homology.

For a Hamiltonian lift $\widetilde c$ of a Reeb chord $c$ under a radial Hamiltonian, choose Darboux charts centered at $\widetilde c(0)$ and $\widetilde c(1)$ compatible with the real involution. More precisely, both charts take values in a symplectic vector space $V$ and represent $\rho$ by linear anti-symplectic involutions $B_-$ and $B$, respectively. In particular, the real Lagrangian corresponds to their fixed subspaces. Let $V^+=\ker(B-\mathrm{Id})$ and $V^-=\ker(B+\mathrm{Id})$. We call the germ $\varphi$ of the time-one Hamiltonian map from the initial chart to the terminal chart the \emph{flight map} (cf. Devaney's construction of semi-Poincar\'e maps for reversible flows \cite[Sec.~7, pp.~104--105]{Devaney}). Since the radial Hamiltonian is invariant under $\rho$, its flow is reversible. The flight map of the Hamiltonian lift of the reflected chord $c^\vee$ (see \cref{subsubsec:chord-indices}) is
$\psi=B_-\varphi^{-1}B$, so the terminal return $S=\varphi\psi$ satisfies
$BSB=S^{-1}$. In the terminal chart the local Lagrangian $L_c$ of
\cref{subsubsec:local-definition} is represented by $M_1=\varphi(\Fix B_-)$. For $u\in M_1$ we have $S^{-1}u=Bu$. The terminal image of the odd iterate $c^k$, $k=2m+1$, is $M_k=S^m(M_1)$.

With respect to the decomposition $V=V^+\oplus V^-$, the vector $Bu-u$ is minus twice the $V^-$-component of $u$ and vanishes precisely when $u\in V^+$. For $u\in M_1$, the vectors $Bu-u$ and $BS^mu-S^mu$ thus measure the normal displacements from $V^+$ of the corresponding points of $M_1$ and $M_k$, respectively. In particular, for $u\in M_1$,
\[
 Bu-u=0\iff u\in M_1\cap V^+,\qquad
 BS^mu-S^mu=0\iff S^mu\in M_k\cap V^+.
\]
These intersections correspond locally to the original chord and its odd iterate, respectively. The following lemma relates the two displacements in an abstract symplectic setting.

\begin{lemma}[Odd-iteration displacement]\label[lemma]{lem:normal-displacement}
Let $V$ be a finite-dimensional symplectic vector space, $B$ a linear anti-symplectic involution with eigenspaces $V^\pm=\ker(B\mp\mathrm{Id})$, and $S$ a germ of a symplectomorphism of $V$ fixing $0$ with $BSB=S^{-1}$. Put $P=\mathrm{d}S(0)$. For any
positive odd integer $k=2m+1$, there is a smooth family of
endomorphisms $T_k(u)$ of $V^-$ near $0$ such that, whenever
$S^{-1}u=Bu$,
\begin{equation}\label{eq:normal-displacement}
 BS^mu-S^mu=T_k(u)(Bu-u),\qquad
 T_k(0)=p_k(P)|_{V^-},
 \quad p_k(z):=\sum_{j=-m}^m z^j.
\end{equation}
If $k$ is admissible for $P$, then $T_k(u)$ is invertible
near $0$. In particular, for the flight-map model above,
if $0$ is isolated in $M_1\cap V^+$, it is also isolated
in $M_k\cap V^+$.
\end{lemma}

\begin{proof}
By reversibility and $S^{-1}u=Bu$, we have
\[
 BS^mu-S^mu=S^{-m-1}u-S^mu
 =\sum_{j=-m}^m\bigl(S^j(Bu)-S^j(u)\bigr).
\]
Let $\pi_-$ be projection onto $V^-$ along $V^+$.
For $u$ sufficiently close to $0$, every $S^j$, $-m\le j\le m$, is defined on the line segment joining $u$ and $Bu$. Since $BS^mu-S^mu\in V^-$, taking the projection of the preceding identity gives
\[
 BS^mu-S^mu
 =\sum_{j=-m}^m\int_0^1
 \pi_-\,\mathrm{d}S^j(u+t(Bu-u))(Bu-u)\,\mathrm{d}t.
\]
As $Bu-u\in V^-$, define
\[
 T_k(u):=\left.\sum_{j=-m}^{m}\int_0^1
 \pi_-\,\mathrm{d}S^j(u+t(Bu-u))\,\mathrm{d}t\right|_{V^-}.
\]
Then $T_k(u)$ depends smoothly on $u$ and the first identity in \eqref{eq:normal-displacement} follows.
Since $BPB=P^{-1}$, the symmetric Laurent sum $p_k(P)$ commutes
with $B$ and preserves $V^-$. Thus $T_k(0)=p_k(P)|_{V^-}$.
Now $p_k(1)=k$, and for $z\ne0,1$,
$p_k(z)=z^{-m}(z^k-1)/(z-1)$.
Admissibility excludes all zeros of $p_k$ from the spectrum
of $P$; hence $T_k(0)$ and nearby $T_k(u)$ are invertible.
In the flight-map model the vanishing of the two displacements
is therefore equivalent for $u\in M_1$ near $0$, which proves
the claimed isolation.
\end{proof}

The following is the real Lagrangian counterpart of the iteration theorem for local Hamiltonian Floer homology in \cite[Thm.~1.1]{GG}.

\begin{proposition}[Admissible iteration]\label[proposition]{prop:local-admissible}
Let $c$ be an isolated Reeb chord, not necessarily prime, and let $P$
be the restricted linearized return map of $c^2$. Suppose $k$ is a positive odd
integer admissible for $P$. Then $c^k$ is isolated and
\begin{equation}\label{eq:local-admissible-shift}
 \HW^{\loc}_{*+i_{L_0}(c^k)}(c^k;\F)
 \cong
 \HW^{\loc}_{*+i_{L_0}(c)}(c;\F).
\end{equation}
\end{proposition}

\begin{proof}
\step{1}{Isolation of the iterated chord}
Choose a radial Hamiltonian $H=h(r)$ with $h'(1)=\A(c)$ and
$h''(1)>0$ as in \cref{subsec:local-hw}. To compare $c$ and $c^k$ in the same Darboux charts at their endpoints, use $kH$ to lift $c^k$, so that both lifts lie on the hypersurface $r=1$. We use the notation $S$, $M_1$ and $M_k$ introduced above.
In the terminal coordinates $(x,y)$, $B(x,y)=(x,-y)$,
so $V^+=L_0$ and $V^-=L_1$.
By applying the matrix decomposition \eqref{eq:radial-contact-matrix} to the doubled chord, the eigenvalues of $\widehat P=\mathrm{d}S(0)$ are those of $P$ together with two eigenvalues $1$, counted with algebraic multiplicity. Thus admissibility holds for $\widehat P$ as well.
By \cref{lem:normal-displacement}, the factorization \eqref{eq:normal-displacement} holds with $\widehat P$ and $u\in M_1$, with $T_k$ invertible near $0$. In particular the iterated chord is isolated.

\step{2}{Common Hessian kernel of generating functions}
By \cref{lem:local-model}, it suffices to show that the reduced generating functions associated with $c$ and $c^k$ have isomorphic local Morse homology. To this end, we construct a homotopy between the reduced functions along which the origin remains a uniformly isolated critical point. To define such a homotopy, we first place the two reduced functions on the same space by identifying the Hessian kernels of the generating functions in suitable coordinates.

As in \cref{subsubsec:local-generating-functions}, choose a common Lagrangian complement $N$ to $L_0$, $T_0M_1$ and $T_0M_k$. Since $N$ is transverse to $L_0$, it is the graph of a symmetric linear map $D:L_1\to L_0$. The symplectic shear $S_D(x,y)=(x-Dy,y)$ makes $N$ vertical and preserves the vertical projection, i.e., $\pi_-\circ S_D=\pi_-$. In the resulting cotangent coordinates, still denoted by $(x,y)$, we write
$M_i=\mathrm{Gr}(\mathrm{d}F_i)$, $F_i(0)=0$, for $i=1,k$.
Use the graph parametrization $u(v)=(v,\mathrm{d}F_1(v))$ of $M_1$, for $v$ near $0$ in $L_0=\R^n\times\{0\}$, and parametrize $M_k$ by $S^m u(v)$. Write these parametrizations
as $(x_i(v),y_i(v))$ in the cotangent coordinates, and put
$f_i=F_i\circ x_i$, $i=1,k$. Both $x_i$ are local diffeomorphisms.
Since the shear preserves the vertical projection, \eqref{eq:normal-displacement} gives $y_k(v)=T_k(u(v))y_1(v)$, where $u(v)$ is expressed in the original coordinates when evaluating $T_k$.
Identifying covectors with vectors by the standard Euclidean inner product, we have $\nabla f_i(v)=Dx_i(v)^{\mathsf T}\nabla F_i(x_i(v))=Dx_i(v)^{\mathsf T}y_i(v)$. Hence
\begin{equation}\label{eq:iteration-gradient}
 \nabla f_k(v)=A(v)\nabla f_1(v),\qquad
 A(v)=Dx_k(v)^{\mathsf T}T_k(u(v))
                 Dx_1(v)^{-\mathsf T}.
\end{equation}
Differentiating \eqref{eq:iteration-gradient} at the origin gives $D^2f_k(0)=A(0)D^2f_1(0)$ since $\nabla f_1(0)=0$. As $A(0)$ is invertible, we have $K=\ker D^2f_1(0)=\ker D^2f_k(0)$.
\step{3}{Homotopy of the reduced generating functions}
Use coordinates $(w,z)\in K\oplus K^\perp$. Since $K=\ker D^2f_i(0)$, the Hessian splits as $0\oplus Q_i$, where $Q_i=D^2f_i(0)|_{K^\perp}$ is nondegenerate. The implicit function theorem therefore gives a unique local smooth map $z=\zeta_i(w)$ with $\zeta_i(0)=0$ and $\partial_z f_i(w,\zeta_i(w))=0$, for $i=1,k$. By the Gromoll--Meyer splitting lemma \cite{GM}, the functions
$G_i(w)=f_i(w,\zeta_i(w))$ are the reduced generating functions whose critical groups appear in \cref{lem:local-model}.

When $K=0$, the reduced space is a point and the conclusion is immediate. Assume henceforth that $K\ne0$. Consider the homotopy
\[
 G^{s}=(1-s)kG_1+sG_k,\qquad s\in[0,1].
\]

\medskip
\noindent \textit{Claim.} The origin is a uniformly isolated critical point of this homotopy.

\smallskip
To prove the claim, it suffices to show that
\[
 \nabla G_k(w)=k\nabla G_1(w)+o(|\nabla G_1(w)|),\qquad w\to0.
\]
Indeed, this estimate implies
\[
 |\nabla G^{s}(w)|\ge(k/2)|\nabla G_1(w)|
\]
on a sufficiently small neighborhood of the origin, uniformly in $s\in[0,1]$. Since the origin is an isolated critical point of $G_1$, the claim follows.

To establish the gradient estimate, we first determine the effect of $A(0)$ in \eqref{eq:iteration-gradient} on the $K$-components of the gradients. Recall that $u:L_0\to M_1$ is the local graph parametrization. For $a\in K$, let $k_a=\mathrm{d}u(0)a$. Then
$k_a\in T_0M_1\cap L_0$; differentiating $S^{-1}u=Bu$ gives
$\widehat P k_a=k_a$. Thus $Dx_k(0)a=Dx_1(0)a$.
For $b\in V^-$ (the original negative eigenspace), symplectic invariance gives
\[
 \omega(k_a,T_k(0)b)
 =\sum_{j=-m}^m\omega(\widehat P^{-j}k_a,b)
 =k\omega(k_a,b).
\]
The shear preserves the horizontal coordinate of $k_a\in L_0$ and the vertical coordinate of $b\in V^-$. Thus this pairing is unchanged in the new cotangent coordinates.
Using \eqref{eq:iteration-gradient} at $v=0$, we obtain
$a^{\mathsf T}A(0)=ka^{\mathsf T}$. With $\pi_K$ the
orthogonal projection onto $K$, this means
\begin{equation}\label{eq:reduced-gradient-projection}
 \pi_K A(0)=k\pi_K.
\end{equation}

Since $\partial_z f_i(w,\zeta_i(w))=0$, we have
\[
 \nabla G_1(w)=\partial_w f_1(w,\zeta_1(w)),\qquad
 \nabla G_k(w)=\partial_w f_k(w,\zeta_k(w)).
\]
Thus
\[
\begin{aligned}
 \nabla G_k(w)-k\nabla G_1(w)
 &=\partial_w f_k(w,\zeta_1(w))-k\nabla G_1(w)\\
 &\quad+\partial_w f_k(w,\zeta_k(w))-\partial_w f_k(w,\zeta_1(w)).
\end{aligned}
\]
For the first difference, applying \eqref{eq:iteration-gradient} and
\eqref{eq:reduced-gradient-projection} to
$\nabla f_1(w,\zeta_1(w))=(\nabla G_1(w),0)$ gives
\[
 \partial_w f_k(w,\zeta_1(w))-k\nabla G_1(w)
 =o(|\nabla G_1(w)|),\qquad
 |\partial_z f_k(w,\zeta_1(w))|=O(|\nabla G_1(w)|).
\]
For the second difference, put $z_t=\zeta_1(w)+t(\zeta_k(w)-\zeta_1(w))$. Then
\[
 -\partial_z f_k(w,\zeta_1(w))
 =\left(\int_0^1 D^2_{zz}f_k(w,z_t)\,\mathrm{d}t\right)
 (\zeta_k(w)-\zeta_1(w)).
\]
The integral converges to the invertible matrix $D^2_{zz}f_k(0)$, hence
$|\zeta_k(w)-\zeta_1(w)|=O(|\nabla G_1(w)|)$.
Since $K=\ker D^2f_k(0)$ and $z\in K^\perp$, we have $D^2_{wz}f_k(0)=0$. Thus
\[
\begin{aligned}
 &\partial_w f_k(w,\zeta_k(w))-\partial_w f_k(w,\zeta_1(w))\\
 &\qquad=\left(\int_0^1 D^2_{wz}f_k(w,z_t)\,\mathrm{d}t\right)
 (\zeta_k(w)-\zeta_1(w))
 =o(|\nabla G_1(w)|).
\end{aligned}
\]
Combining the two estimates gives
$\nabla G_k(w)=k\nabla G_1(w)+o(|\nabla G_1(w)|)$.
This proves the claim.
By the homotopy invariance of local Morse homology under uniform isolation \cite[Sec.~3.1]{GG}, and since positive scaling leaves the critical groups unchanged, we obtain
\[
 C_*(G_k,0;\F)\cong C_*(kG_1,0;\F)\cong C_*(G_1,0;\F).
\]
Finally \cref{lem:local-model} identifies these critical
groups with the two sides of \eqref{eq:local-admissible-shift},
respectively.
\end{proof}

\subsection{Barcodes and local Floer homology at their endpoints}\label{subsec:barcode}
\subsubsection{The persistence module and its barcode}
Let $\mathbb F$ be a field. A \emph{persistence module} over $\R_{>0}$ consists of vector spaces $V^t$ over $\mathbb F$ for $t>0$ and linear structure maps
\[
 \iota^{s,t}:V^s\longrightarrow V^t,\qquad 0<s\le t,
\]
satisfying $\iota^{t,t}=\mathrm{id}_{V^t}$ and $\iota^{s,u}=\iota^{t,u}\circ\iota^{s,t}$ for $0<s\le t\le u$. It is \emph{pointwise finite-dimensional} if each $V^t$ is finite-dimensional.

For an interval $I\subset\R_{>0}$, the \emph{interval module} $\mathbb F_I$ is given by
\[
 \mathbb F_I^t:=
 \begin{cases}
 \mathbb F,&t\in I,\\
 0,&t\notin I,
 \end{cases}
 \qquad
 \iota_I^{s,t}:=
 \begin{cases}
 \mathrm{id},&s,t\in I,\\
 0,&\text{otherwise}.
 \end{cases}
\]
By the interval decomposition theorem \cite{CB}, every pointwise finite-dimensional persistence module over $\R_{>0}$ admits a decomposition into interval modules,
\[
 V\cong\bigoplus_{I\in\mathcal B}\mathbb F_I,
\]
with the multiset of intervals $\mathcal B$, called its \emph{barcode}, uniquely determined up to permutation. For a graded persistence module whose structure maps preserve the grading, the interval decomposition is taken degreewise. Each bar therefore carries a homological degree, denoted by $\deg(I)$.

We apply this description to the graded persistence module formed by the groups
\[
 V_*^t:=\HW_*^{<t}(W,L;\F),\qquad t>0,
\]
with the maps induced by action sublevel inclusions. Suppose that $Y=\partial W$ carries only finitely many prime brake orbits. By \cref{subsec:cijt}, the action spectrum is locally finite and all Reeb chords are isolated; the construction in \cref{subsec:global-hw} gives finite-dimensional groups at each cutoff. By the interval decomposition above, we have
\[
 \dim_{\F}\HW_d^{<t}(W,L;\F)
 =\#\{I\in\mathcal B\mid \deg(I)=d,\ t\in I\},
\]
counting bars with multiplicities.

By \cref{prop:uniform-shift}, every bar has length at most $B_0$. In particular, every bar is bounded. The structure maps are isomorphisms within spectral gaps, and the strict sublevel convention (taking the direct limit from below at each positive cutoff) implies that every bar is of the form $I=(a,b]$, with
\[
 a\in\mathcal S(\alpha,\Lambda)\cup\{0\},\qquad
 b\in\mathcal S(\alpha,\Lambda),\qquad 0\le a<b.
\]
Its length is $b-a$.

\subsubsection{The action-window exact sequence and bar endpoints}
Let $a>0$ be an action value and choose $0<\epsilon<a$ so small that the cutoffs $a-\epsilon$ and $a+\epsilon$ are regular (i.e., outside the Reeb chord spectrum) and $a$ is the only action value in $[a-\epsilon,a+\epsilon)$. The action-window wrapped Floer homology decomposes into the local groups:
\begin{equation}\label{eq:window}
 \HW_*^{[a-\epsilon,a+\epsilon)}(W,L;\F)\cong
       \bigoplus_{\A(c)=a}\HW_*^{\loc}(c;\F).
\end{equation}
Indeed, choose an admissible Hamiltonian $H$ with slope greater than $a+\epsilon$ and with $r_{\max}$ sufficiently close to $1$. By local energy separation, a strip joining distinct isolating neighborhoods has energy bounded away from zero. In a shrinking action window the perturbed action difference tends to zero, excluding such strips. The window complex splits into the local complexes. See \cite[Secs.~4--5]{ML} for the local wrapped theory and its local-to-global filtration.

The short exact sequence of the filtered complexes gives, after the direct limit, the long exact sequence
\begin{equation}\label{eq:window-les}
\cdots\longrightarrow \HW_*^{<a-\epsilon}(W,L;\F)
 \xrightarrow{\iota_*} \HW_*^{<a+\epsilon}(W,L;\F)
 \longrightarrow \HW_*^{[a-\epsilon,a+\epsilon)}(W,L;\F)
 \xrightarrow{\partial}\cdots .
\end{equation}
Here $\iota_*$ is the structure map and $\partial$ lowers degree by one. Counting bars with multiplicities, for each $d\in\Z$ put
\[
\begin{aligned}
 N_d^{\mathrm{bir}}(a)&:=\#\{\text{bars of degree }d\text{ born at }a\},\\
 N_d^{\mathrm{dea}}(a)&:=\#\{\text{bars of degree }d\text{ dying at }a\}.
\end{aligned}
\]
Restricting the interval decomposition to the two cutoffs gives $N_d^{\mathrm{bir}}(a)=\dim_{\F}\operatorname{coker}\iota_*$ and $N_d^{\mathrm{dea}}(a)=\dim_{\F}\ker\iota_*$ in degree $d$. Exactness of \eqref{eq:window-les} identifies the local sum in degree $d$ as an extension of the kernel in degree $d-1$ by the cokernel in degree $d$. Consequently, by \eqref{eq:window},
\begin{equation}\label{eq:bar-count-degree}
 N_d^{\mathrm{bir}}(a)+N_{d-1}^{\mathrm{dea}}(a)=\sum_{\A(c)=a}\dim_{\F}\HW_d^{\loc}(c;\F).
\end{equation}
In particular, if a degree-$d$ bar $(a_0,b_0]$ has positive birth action, there are isolated chords $c,c'$ with
\begin{equation}\label{eq:bar-endpoints}
 \begin{aligned}
 &\A(c)=a_0,\qquad \HW_d^{\loc}(c;\F)\ne0,\\
 &\A(c')=b_0,\qquad \HW_{d+1}^{\loc}(c';\F)\ne0.
 \end{aligned}
\end{equation}
By \eqref{eq:local-support}, these chords satisfy
\begin{equation}\label{eq:bar-endpoint-indices}
\begin{aligned}
 i_{L_0}(c)&\le d\le i_{L_0}(c)+\nu_{L_0}(c),\\
 i_{L_0}(c')&\le d+1\le i_{L_0}(c')+\nu_{L_0}(c').
\end{aligned}
\end{equation}
Note that several Reeb chords may have the same action.

\subsection{Support and rank at CIJT events}
The following proposition is the counterpart for wrapped Floer homology
of real Lagrangians of the closed-orbit estimates in
\cite[Lems.~4.9 and~4.11]{CGG}.
\begin{proposition}[Support concentration and rank bound]\label[proposition]{prop:bound}
Suppose $\partial W$ has $r$ prime brake orbits and is $L_0$-dynamically convex. At every sufficiently large cutoff $C_s$ from \cref{thm:jump}, the following hold:
\begin{enumerate}
 \item \textup{(Support concentration)}
 \[
 \operatorname{supp}\HW_*^{<C_s}(W,L;\F)\subseteq\{R_{is}\mid i\text{ a cluster}\}.
 \]
 In particular, the group is supported in even degrees, so its total rank equals its Euler characteristic.
 \item \textup{(Rank bound)}
 \[
 \dim_{\F}\HW_*^{<C_s}(W,L;\F)\le 2r.
 \]
\end{enumerate}
\end{proposition}
\begin{proof}
\step{1}{Show that the endpoints of a bar at high action belong to one cluster}
Let $(a,b]$ be a degree-$d$ bar with $a>0$. By \eqref{eq:bar-endpoints} choose chords $c,c'$ with actions $a,b$ and nonzero local groups in degrees $d,d+1$, respectively. The chords $c$ and $c'$ may be chosen arbitrarily among the summands in \eqref{eq:window} contributing to the corresponding degrees. Suppose that $c$ belongs to cluster $i$ and $c'$ to cluster $i'$. Write $\sigma_i:=a_{ij}/\Delta_{ij}$ for the common ratio of cluster $i$ (independent of $j$). By the definition of the mean $L_0$-index and the bound $\nu_{L_0}\le n-1$,
\[
 i_{L_0}(c_{ij}^k)=k\Delta_{ij}+o(k),\qquad
 i_{L_0}(c_{ij}^k)+\nu_{L_0}(c_{ij}^k)=k\Delta_{ij}+o(k).
\]
The estimates are uniform over the finitely many prime Reeb chords. Using \eqref{eq:bar-endpoint-indices} and the scaling of the action, we obtain
\[
 d=\frac{a}{\sigma_i}+o(a),\qquad d+1=\frac{b}{\sigma_{i'}}+o(b).
\]
By \cref{prop:uniform-shift}, $b-a\le B_0$, so $b/a\to1$ as $a\to\infty$. Subtracting the two estimates and dividing by $a$ gives
\[
 \frac1{\sigma_{i'}}-\frac1{\sigma_i}=o(1).
\]
Since there are finitely many positive ratios, their distinct reciprocal values have positive separation. Thus $i=i'$ whenever $a$ is sufficiently large.

\step{2}{Locate the birth at the CIJT event in that cluster}
If the bar crosses a large regular cutoff $C_s$, then $a<C_s<b$ and $a\ge C_s-B_0$. Thus Step~1 gives a common cluster $i$ for its two ends. Write $c=c_{ij}^k$ and $c'=c_{ij'}^{k'}$. By \hyperlink{lc:action}{\textup{(LC3)}}, $k\le 2m_{ijs}$ and $k'>2m_{ij's}$. By \eqref{eq:sep-after} and \eqref{eq:bar-endpoint-indices},
\[
       d+1\ge i_{L_0}(c')\ge R_{is}+1 .
\]
At birth, \eqref{eq:bar-endpoint-indices} gives $d\le i_{L_0}(c)+\nu_{L_0}(c)$. If $k<2m_{ijs}$, \eqref{eq:sep-before} gives $d\le R_{is}-1$, a contradiction. At $k=2m_{ijs}$ \eqref{eq:sep-selected} now gives
\begin{equation}\label{eq:topbirth}
 c=c_{ij}^{2m_{ijs}},\qquad d=i_{L_0}(c)+\nu_{L_0}(c)=R_{is} .
\end{equation}
Thus each birth of a bar crossing $C_s$ occurs in degree $i_{L_0}(c)+\nu_{L_0}(c)$, and its bar degree is $R_{is}$. This proves support concentration.

\step{3}{Sum the possible births}
For each pair $(a,d)$ which gives at least one surviving bar, every nonzero degree-$d$ summand at $a$ satisfies \eqref{eq:topbirth}, since the birth-level summand in Step~1 was arbitrary. Its dimension is at most one by \cref{lem:top}. The number of surviving bars with this pair $(a,d)$ is bounded by the number $N_d^{\mathrm{bir}}(a)$ of all degree-$d$ bars born at $a$. By the multiplicity identity \eqref{eq:bar-count-degree} and the nonnegativity of $N_{d-1}^{\mathrm{dea}}(a)$,
\[
 N_d^{\mathrm{bir}}(a)\le\sum_{\A(c)=a}\dim_{\F}\HW_d^{\loc}(c;\F).
\]
By \eqref{eq:topbirth} and \cref{lem:top}, the right-hand side is bounded by the number of selected Reeb chords with action $a$ and $i_{L_0}(c)+\nu_{L_0}(c)=d$. On summing over $(a,d)$, each Reeb chord selected at the CIJT event is counted at most once: its action and $i_{L_0}(c)+\nu_{L_0}(c)$ are fixed. There are $2r$ prime Reeb chords, each with one iteration selected at the CIJT event. This proves the rank bound. Since each $R_{is}$ is even, the support is contained in the even degrees. 
\end{proof}

\section{The doubling Smith inequality for brake chords}\label{sec:smith}
\subsection{A review of Smith-type inequalities}
Classical Smith theory \cite{Smith_1938_transI,Smith_1939_transII,Smith_1941_transIII,Bredon72} gives the inequality
\begin{equation}\label{eq:topSmith}
 \dim H^*(M;\F)\geq\dim H^*(M^{\mathrm{inv}};\F)
\end{equation}
for a compact smooth manifold $M$ with a smooth involution, where $M^{\mathrm{inv}}$ is its fixed point set. Here and throughout this section, dimensions denote total dimensions, and Floer groups are taken over $\F$. The analogous inequality for a cyclic group of prime order holds over the field of that characteristic.

Seidel and Smith \cite{SS} established a Floer-theoretic counterpart of \eqref{eq:topSmith}. Let $(M,\omega=\mathrm{d}\alpha)$ be an exact symplectic manifold, convex at infinity, with a symplectic involution $\iota$ and two invariant exact Lagrangians $\mathcal L_0,\mathcal L_1$. Write $M^{\mathrm{inv}}=\operatorname{Fix}(\iota)$ and $\mathcal L_j^{\mathrm{inv}}=\mathcal L_j\cap M^{\mathrm{inv}}$. The latter are Lagrangian in the fixed symplectic manifold.

For a Floer strip $u$ contained in $M^{\mathrm{inv}}$ and invariant Floer data, the linearized operator splits into invariant and anti-invariant parts,
\[
 D_u=D_u^{\mathrm{inv}}\oplus D_u^{\mathrm{anti}}.
\]
The first part governs deformations inside the fixed locus, and the second governs normal deformations. Ordinary transversality in the fixed locus does not ensure equivariant transversality in the ambient manifold: the normal operators can have a topological index obstruction. A stable normal trivialization provides a sufficient topological condition for achieving the equivariant transversality used in localization, after stabilization and suitable choices of Floer data; see \cite[Section~3e]{SS}.

For noncompact Lagrangians, the relative convexity condition of \cite[Section~3a]{SS} is needed.
For $(M,\omega=\mathrm{d}\alpha)$ with a compatible almost complex structure $J$, and $\mathcal L_0,\mathcal L_1$ two Lagrangians of $M$, we say the pair $(\mathcal L_0,\mathcal L_1)$ satisfies \emph{relative convexity at infinity} if: 
\begin{enumerate}[label=(\arabic*)]
    \item Both $\alpha \vert_{\mathcal L_0}$ and $\alpha\vert_{\mathcal L_1}$ are exact one-forms;
    \item $\mathcal L_0\cap \mathcal L_1$ is compact;
    \item There is an exhaustion $U_1\subset U_2\subset \cdots $ of $M$ by open sets with compact closure such that, for a connected compact Riemann surface $S$ with nonempty boundary and a nonconstant $J$-holomorphic map $u:S\to M$,
    \[
      u(\partial S)\subset \mathcal L_0\cup \mathcal L_1\cup U_k \Rightarrow u(S)\subset U_{k+1}.
     \]
\end{enumerate}

Let $n_{\mathrm{anti}}$ denote the complex codimension of the fixed locus.
\begin{definition}\label[definition]{def:stablenormal}
    A \emph{stable normal trivialization} consists of the following data:
    \begin{itemize}
        \item A trivialization of unitary vector bundles over $M^{\mathrm{inv}}$,
        \begin{equation*}
            \Phi:TM^{\mathrm{anti}}\oplus \C^N\to \C^{n_{\mathrm{anti}}+N}
        \end{equation*}
        for some $N\geq 0$.
        \item A Lagrangian subbundle $\Lambda_0\subset (TM^{\mathrm{anti}}\oplus \C^N)\vert_{[0,1]\times \mathcal L_0^{\mathrm{inv}}}$ such that $\Lambda_0\vert_{\{0\}\times \mathcal L_0^{\mathrm{inv}}}=T\mathcal L_0^{\mathrm{anti}}\oplus \R^N$ and $\Phi(\Lambda_0\vert_{\{1\}\times \mathcal L_0^{\mathrm{inv}}})=\R^{n_{\mathrm{anti}}+N}$.
        \item A Lagrangian subbundle $\Lambda_1\subset (TM^{\mathrm{anti}}\oplus \C^N)\vert_{[0,1]\times \mathcal L_1^{\mathrm{inv}}}$ such that $\Lambda_1\vert_{\{0\}\times \mathcal L_1^{\mathrm{inv}}}=T\mathcal L_1^{\mathrm{anti}}\oplus i\R^N$ and $\Phi(\Lambda_1\vert_{\{1\}\times \mathcal L_1^{\mathrm{inv}}})=i\R^{n_{\mathrm{anti}}+N}$.
    \end{itemize}
    Here $TM^{\mathrm{anti}}$ is the normal bundle to the fixed locus $M^{\mathrm{inv}}$. The bundles $T\mathcal L_0^{\mathrm{anti}},T\mathcal L_1^{\mathrm{anti}}$ are the corresponding normal bundles to $\mathcal L_0^{\mathrm{inv}},\mathcal L_1^{\mathrm{inv}}$. If this exists, we say that $(M,\mathcal L_0,\mathcal L_1)$ has stably trivial normal structure. 
\end{definition}

\begin{theorem}[{\cite[Corollary~1.1]{SS}}]\label{thm:sympinv}
Under the above exactness and convexity assumptions, if a stable normal trivialization exists, then
\[
 \dim\HF_{M^{\mathrm{inv}}}(\mathcal L_0^{\mathrm{inv}},\mathcal L_1^{\mathrm{inv}})
 \leq \dim\HF_M(\mathcal L_0,\mathcal L_1).
\]
\end{theorem}

We prove \eqref{eq:smith} by applying \cref{thm:sympinv} to a symplectic involution on a product space associated with the anti-symplectic involution $\rho$.  Let $\rho(z)=\bar z$. We are still working in the case where $W\subset \C^n$ is a compact domain with smooth boundary, star-shaped about the origin and invariant under $\rho$. Notice that we do \emph{not} impose $W=-W$ here.

Fix $a>0$ such that both $a$ and $2a$ are regular cutoffs. Take an autonomous $\rho$-invariant Hamiltonian $H$ of slope $a$, whether degenerate or not, the Lagrangian Floer homology $\HF(\phi_H^1\widehat{L},\widehat{L})$ can be defined. Moreover, a compact perturbation of Hamiltonian leaving the slope $a$ fixed gives a continuation isomorphism.  To make notation simpler, we denote $\phi_H^1=\phi$ and $K:=\phi(\widehat{L})$. Then by a standard argument as in \cite[Proposition 2.13]{KKK} or \cite[Remark 2.2]{KimKwonSmith}, we have 
 \begin{equation}\label{eq:iso1}
   \HW^{<a}(W,L;\F)\cong \HF(K,\widehat{L}).  
 \end{equation}
 Besides, the Hamiltonian $2H$ has slope $2a$ and time-one map $\phi^2$ and it gives
 \begin{equation}\label{eq:iso2}
     \HW^{<2a}(W,L;\F)\cong\HF (\phi^2\widehat{L},\widehat{L}).
 \end{equation}
 \begin{remark}
     Since $\rho$ is anti-symplectic and $H$ is $\rho$-invariant, $\rho\phi\rho=\phi^{-1}$, then by $\widehat{L}=\Fix(\rho)$, 
     \begin{equation*}
         \rho K=\phi^{-1}(\widehat{L}).
     \end{equation*}
 \end{remark}
\subsection{The product pair and relative convexity}\label{subsec:product-pair}
 Consider the product space $X=\widehat{W}\times \widehat{W}$ with primitive $\lambda_X=\widehat\lambda\oplus\widehat\lambda$. Consider the swapping map 
 \[
     \sigma:X\to X, \sigma(x,y)=(y,x).
 \]
 The map $\sigma$ preserves $\lambda_X$, hence it is a symplectic involution. Take two Lagrangians $A:=K\times K$, $B:=\{(x,\rho x):x\in \widehat{W}\}$ the graph of $\rho$ in the product space. Since $K$ is exact,  so is $A$. $B$ is also exact, because $\widehat\lambda+\rho^*\widehat\lambda=0$. Both $A$ and $B$ are invariant under $\sigma$. We let $X^{\sigma}$ denote the invariant submanifold under the action of $\sigma$ which is exactly the diagonal. And $A^{\sigma}:=A\cap X^{\sigma}$ and $B^{\sigma}:=B\cap X^{\sigma}$.
 
 The diagonal map $x\mapsto(x,x)$ and the graph map $x\mapsto(x,\rho(x))$ give, respectively,
\[
 A^\sigma\cap B^\sigma\cong K\cap\widehat L,\qquad
 A\cap B\cong K\cap\rho K.
\]
Geometrically, a point in $K\cap\rho K$ is the midpoint of a Hamiltonian chord of $2H$ with both endpoints on $\widehat L$. Thus $A\cap B$ can be identified with $\phi^2\widehat L\cap\widehat L$.
The compactness of $A\cap B$ and $K\cap\widehat L$ follows from the regularity of the slopes of $2H$ and $H$, respectively. Now to apply localization one needs a $C^0$-bound on the images of holomorphic strips with boundary on the two noncompact Lagrangians. Besides,a new issue occurs when taking the product. Namely, a region where one coordinate stays bounded while the other escapes is not bounded in the product space. So we need to control the two coordinates simultaneously. 

For this, we define an exhaustion of $X$ by taking the sublevel sets of a function $F:X\to [0,+\infty)$ (we will call this function an exhaustion as well). Recall that for an almost complex structure $J$, put
 \[
     \mathrm{d}^c F:=-\mathrm{d} F\circ J.
 \]
 And $F$ is called $J$-plurisubharmonic when 
 \[
     \mathrm{d}\mathrm{d}^c F(v,Jv)\geq 0, \quad \text{for every tangent vector }v.
 \]
 The reason we consider such function is for $u$ satisfies $J$-Cauchy-Riemann equation, $F\circ u$ will be subharmonic, then a maximum principle applies. The following lemma also verifies the relative convexity condition.
 \begin{lemma}\label[lemma]{lem:relativeconvexity}
    There is a $\sigma$-invariant compatible product almost complex structure on $X$ and a proper plurisubharmonic exhaustion $F$ for it with 
    \begin{equation}\label{eq:boundexhaustion}
        \mathrm{d}^c F\vert_{TA}=\mathrm{d}^c F\vert_{TB}=0.
    \end{equation}
    For every $c>0$, any finite-energy Hamiltonian perturbed Floer strip
    \[
        u:\R\times[0,1]\to X, \quad u(s,0)\in A,\quad u(s,1)\in B,
    \]
    whose perturbation is supported in $\{F<c\}$ and whose asymptotics are contained in $\{F<c\}$, satisfies 
    \[
        u(\R\times[0,1])\subset\{F\leq c\}.
    \]
    Here, support of the perturbation in $\{F<c\}$ means that outside this sublevel the equation agrees with the unperturbed $J$-holomorphic strip equation.
 \end{lemma}
 \begin{proof}
     Choose a compatible $J$ with $\mathrm{d} \rho\circ J=-J\circ \mathrm{d}\rho$ and of contact type on the cylindrical end. Such a choice comes from taking a $\rho$-invariant inner product on $\xi$. Then set $J(r\partial_r)=R_{\alpha}$ on the radial plane. The plurisubharmonic function will be chosen with respect to this $J$.
     
     Choose a smooth function $f:\widehat{W}\to \R$ which is zero on a neighborhood of $W$ and only depends on $r$-coordinates in $([1,\infty)\times \partial W)$. We further assume in the cylindrical end, $f'$ and $f''$ are nonnegative and $f(r)\to \infty$ as $r\to \infty$. Besides, take $f'(r)=0$ where $K$ fails to be conical. This is possible since on the end $\phi(r,y)=(r,\varphi_\alpha^a(y))$.

     Since $J$ is of contact type, $\mathrm{d}^c f=f'(r)\widehat\lambda$. And one can easily check $F:X\to \R$ defined as 
     \[
         F(x,y):=f(x)+f(y), \quad \text{for }(x,y)\in (\widehat{W},\widehat{W})
     \]
     is proper and plurisubharmonic for $J\oplus J$.

     We then check \eqref{eq:boundexhaustion}. When $\mathrm{d} f= 0$, we are done. When $\mathrm{d} f\neq 0$, the end of $K$ can be written as a half-infinite interval times $\varphi_\alpha^a(\Lambda)$, so $\widehat\lambda\vert_{TK}=0$. Notice that when one of $(x,y)$ are large, this holds as well. Moreover, for $(v,\mathrm{d} \rho v)$, $\mathrm{d}^c F\vert_{TB}=0$ follows from $f\circ \rho =f$ and $\rho^* \mathrm{d}^cf=-\mathrm{d}^c f$. 

     For the strip estimate, if $F\circ u$ exceeds $c$, it attains a maximum above $c$ because of the asymptotic conditions. On the region where $F\circ u>c$, the function is subharmonic and its normal derivative along the strip boundary vanishes by \eqref{eq:boundexhaustion} and the Cauchy--Riemann equation. The strong maximum principle and the Hopf boundary point lemma imply that on any component containing such a maximum the function is constant. This contradicts continuity at the boundary of that component or the asymptotic conditions. The same argument is uniform for perturbations supported in a common sublevel.

     For relative convexity, take $U_k=\{F<k\}$ after an increasing reindexing if necessary. For a connected compact Riemann surface as in the definition, a maximum of $F\circ u$ above $k$ cannot lie on the portion of the boundary mapped into $U_k$. Along the remaining boundary the normal derivative vanishes by \eqref{eq:boundexhaustion}. The same maximum principle implies that $F\circ u$ is constant if such a maximum occurs. In the constant case above $k$, Stokes' theorem gives a simpler exclusion after enlarging $U_k$ to contain $A\cap B$: the boundary lies in $A\cup B$, and each boundary component lies entirely in one of the disjoint Lagrangians outside $U_k$. Exactness then forces the symplectic area to vanish, contrary to nonconstancy. Consequently $u(S)\subset U_{k+1}$.
 \end{proof}
 \begin{remark}\label[remark]{rem:transverse}
If we assume $A$ intersects transversely with $B$, the exactness of the symplectic form rules out nonconstant disk and sphere bubbles, hence the compactness of the moduli space can be established. However, the transversality issues are a bit more subtle. In general, we need to take a generic almost complex structure which necessarily breaks any symmetry. But in our case, we can take $c$ sufficiently large, and perturb the almost complex structure inside $\{F< c\}$ and preserve the $\sigma$-invariant property outside $\{F<c\}$ where \eqref{eq:boundexhaustion} still holds. Since the perturbation and asymptotics lie in a smaller sublevel, all Floer strips stay inside $\{F<c\}$, we can still achieve transversality. Then by a standard gluing argument, $\HF_X(A,B)$ is well-defined for $A\pitchfork B$. \cref{lem:relativeconvexity} also gives the reason why we can define a Floer theory inside the fixed locus $X^{\sigma}$. 
\end{remark}

\subsection{Unfolding Floer strips}
The goal of this subsection is to prove the following lemma:
 \begin{lemma}\label[lemma]{lem:dimensionidentity}
     The fixed and ambient intersection groups satisfy
         \begin{align}
            \label{eq:invpart} \dim \HF_{X^{\sigma}}(A^{\sigma}, B^{\sigma}) & =\dim\HF_{\widehat{W}}(K,\widehat{L}), \\
            \label{eq:wholepart} \dim \HF_{X}(A,B) &=\dim \HF_{\widehat{W}}(K,\rho K).
         \end{align}
 \end{lemma}

 \begin{proof}
     First, under the trivial map $\widehat{W}\to X$, $x\mapsto (x,x)$, the fixed locus $X^{\sigma}$ is $(\widehat{W},2\mathrm{d}\widehat\lambda)$ and $A^{\sigma}, B^{\sigma}$ can be identified with $K$ and $\widehat{L}$. Multiplying the symplectic form by $2$ changes neither compatible almost complex structures nor holomorphic strips used to define the differential. Furthermore, if we use a Hamiltonian perturbation to ensure the nondegeneracy of intersections, multiplying its Hamiltonian by two also keeps the associated Hamiltonian vector fields. Thus \eqref{eq:invpart} holds.

     We then prove \eqref{eq:wholepart}.   It remains to show that the Floer strips used to define the differential maps can be identified. Once this is finished, we actually build an isomorphism between the two sides of \eqref{eq:wholepart} which is stronger than the rank identity. 
     
     We will use a similar folding and unfolding  argument as in \cite{WehrheimWoodward} or \cite[Lemma 2.9]{Hendricks17}.  \caseof{1}{The transverse case} Assume $A$ intersects transversely with $B$ or equivalently, $K$ intersects $\rho K$ transversely.  A strip $u:\R\times[0,1]\to X$ with coordinates $(s,\tau)$ can be rewritten as $u=(u_1,u_2)$. Assume $u$ has  bottom boundary on $A$ and top boundary on $B$ which means that $u_1(s,0),u_2(s,0)\in K$ and $u_2(s,1)=\rho(u_1(s,1))$. We now \emph{unfold} this strip to obtain a strip in $\widehat{W}$ with boundary $K$ and $\rho K$. Define
    \begin{equation}\label{eq:foldstrip}
     w(s,\tau):=\begin{cases}
         u_1(s,\tau), & 0\leq \tau\leq 1, \\
         \rho(u_2(s,2-\tau)), & 1\leq \tau\leq 2.
     \end{cases}
    \end{equation}
    Notice that the traces at $\tau=1$ agree by the boundary condition described above. Choose a smooth family of almost complex structures $J_{\tau}$ on $[0,2]$ first. Then on the product coordinate $q\in [0,1]$ for $u$, we use almost complex structures $(J_q,-\rho_*J_{2-q})$ for $(u_1,u_2)$. We actually impose no constraint of almost complex structure on each single factor. After writing down the Floer equation satisfied by $u_1$ and $u_2$, a direct computation shows that 
    \[
        \partial_sw-J_{\tau}\partial_{\tau}w=0,
    \]
    for all $\tau\in [0,2]$. At the seam $\tau=1$, the two halves have the same value and same $\partial_sw$. Since $\partial_\tau w=-J_{\tau}(w)\partial_sw$ and the almost complex structures are the same $J_1$, $\partial_\tau w$ agree too. Thus $w$ is $C^1$ across the seam, then $w$ is actually smooth by elliptic regularity. Thus $w$ is a Floer strip with boundary $K$ at $\tau=0$ and $\rho K$ at $\tau=2$.  Moreover, $w$ is regular if and only if $u$ is regular. 

    Conversely, restricting $w$ to the two halves recovers $u$. Given a strip $w:\R\times [0,2]\to \widehat{W}$ with $w(s,0)\in K$ and $w(s,2)\in \rho K$, define $u:\R\times [0,1]\to X$ as 
    \[
        u(s,q):=(w(s,q),\rho(w(s,2-q))),\quad 0\leq q\leq 1.
    \]
    The boundary conditions show $u(s,q)$ has boundary $A$ and $B$. By the same argument, smoothness of $w$ implies smoothness of $u$ and once again the regularity of $w$ is equivalent to regularity of $u$. 

    \caseof{2}{The nontransverse case} For a small compactly supported Hamiltonian diffeomorphism $\psi$, define $\vartheta:=\rho\circ \psi$. $A$ intersects transversely with $\Gamma_\vartheta$ if and only if $K$ intersects transversely with $\vartheta^{-1}K$, where $\Gamma_\vartheta$ is the graph of $\vartheta$. Thus we take such a $\vartheta$ and it gives a compactly supported Hamiltonian isotopy on the graph. After taking a cutoff near its moving part, we obtain a Hamiltonian isotopy which is compactly supported on the whole product space.

    Replace $\rho$ on the second half of \eqref{eq:foldstrip} by $\vartheta^{-1}$. Choose regular width-two data $J_\tau$ equal to $J$ outside a compact set in $\widehat W$. The corresponding split folded structure is
\[
 \mathcal J_\tau=J_\tau\oplus(-\vartheta_*J_{2-\tau}).
\]
Since $\vartheta=\rho$ outside a compact set and $\rho$ is anti-holomorphic for $J$, each factor agrees with $J$ outside a compact set in its own copy of $\widehat W$.

    The split structure need not agree with $J\oplus J$ outside a compact set in the product. To address this, choose the radial exhaustion $f$ in \cref{lem:relativeconvexity} to vanish on a sufficiently large compact region containing the supports of the changes in both factors, the moving part of the graph (in both projections), and the projections of $A\cap\Gamma_\vartheta$. In particular, $F(x,y)=f(x)+f(y)$ vanishes at the asymptotic intersection points. For each factor choose a smooth homotopy of compatible almost complex structures from its folded datum to $J$, constant outside that compact region. Such homotopies exist by contractibility of the space of compatible structures, using a pointwise interpolation which is constant where the endpoints agree.

    Fix $0<b<c$ and use a smooth cutoff depending on $F$ to evaluate these homotopies, obtaining a block-diagonal compatible structure $J_{\mathrm{fold},\tau}$ equal to $\mathcal J_\tau$ on $\{F\leq b\}$ and to $J\oplus J$ on $\{F\geq c\}$. At any point where $\mathrm{d}f$ in a factor is nonzero, the complex structure in that factor is unchanged during the interpolation. Hence, writing $\mathrm{d}^c_J F=-\mathrm{d}F\circ J$ for the dependence on the complex structure, we have
\[
 \mathrm{d}^c_{J_{\mathrm{fold},\tau}}F
 =\mathrm{d}^c_{J\oplus J}F.
\]
The right-hand side is independent of $\tau$; its differential is nonnegative on the complex lines of the block-diagonal interpolated structure, since on each modified factor $f$ is locally constant wherever the structure differs from $J$. Thus $F\circ u$ is subharmonic for strips with either the split or interpolated data, and its normal derivative on the boundary vanishes. For the perturbed graph, the latter follows from the original boundary identity outside its moving part and from the vanishing of $\mathrm{d}F$ on the moving part. By the maximum principle and the asymptotics, every such strip lies in $\{F=0\}$. In particular the two equations and their linearizations coincide on a neighborhood of all these strips. The unfolded regular data therefore give regular product data, and the associated ordinary Floer complexes are identified. The compactly supported Hamiltonian isotopies and continuation invariance identify their homologies with those of the original pairs, proving \eqref{eq:wholepart}.
 \end{proof}
 
 \subsection{Stable normal trivialization and the proof of \texorpdfstring{\Cref{thm:global-smith}}{the doubling Smith theorem}}
We first prove the existence of stable normal trivialization in the sense of \Cref{def:stablenormal}. Since both $A^{\sigma}$ and $B^{\sigma}$ are contractible, the proof is straightforward.
\begin{lemma}\label[lemma]{lem:stablenormal}
    The quadruple $(X,A,B,\sigma)$ admits a stable normal trivialization.
\end{lemma}
\begin{proof}
    The normal bundle to the fixed locus $X^{\sigma}$ is the negative eigenspace of $\mathrm{d}\sigma$ denoted by  
    \[
        N_{(x,x)}^-=\{(v,-v):v\in T_x\widehat{W}\}.
    \]
    This can be identified with $T\widehat{W}$ with the Hermitian metric differing by a factor of two. The normal for $A^{\sigma}$  consists of the vectors $(v,-v)$ with $v\in T_x K$. For the normal bundle to $B^{\sigma}$, tangency to the graph gives $\mathrm{d}\rho_x v=-v$ at $x\in \widehat{L}$. Thus its fiber can be identified with $i\R^n$ if we use standard complex coordinates and take $\rho$ the complex conjugation.

    Since $\widehat{W}\cong \C^n$ is contractible, we can fix a unitary trivialization of $N^-$. For $B$-boundary, the normal bundle $TB^{\sigma,-}:=TB\cap N^-$  has base $\widehat{L}$. Denote by
    \[
        G_B(x)\subset \C^n
    \]
    the fiber of $TB^{\sigma,-}$ at a point $x\in\widehat{L}$ under this trivialization. Then we can deform $G_B(x)$ for every $x$ to the same Lagrangian subspace $G_B(0)$ since $\widehat{L}$ is contractible and use a path of unitary matrices such that $G_B(0)$ can be deformed to $i\R^n$. Furthermore, this homotopy can be modified to be smooth easily. This is the desired Lagrangian subbundle $\Lambda_1$ as in \Cref{def:stablenormal} constructed using the homotopy. 

    The $A$ part is similar. The corresponding bundle will be $TA^{\sigma,-}=TA\cap N^-$. Since $K=\phi(\widehat{L})$ is also contractible, then we can construct a homotopy from $G_A(x)$ to $\R^n$ and obtain the Lagrangian subbundle $\Lambda_0$. 
\end{proof}
\begin{proof}[Proof of \Cref{thm:global-smith}]
    The swapping map $\sigma$ is a symplectic involution for the product complex structure, and preserves $A$ and $B$. $A\cap B$ and $A^{\sigma}\cap B^{\sigma}$ are all compact. \Cref{lem:relativeconvexity} and \Cref{rem:transverse} guarantee the well-definedness of the Floer groups. And \Cref{lem:stablenormal} gives the stably trivial normal structure, now we can apply \Cref{thm:sympinv} and get:
    \[
        \dim \HF_{X^{\sigma}}(A^{\sigma},B^{\sigma})\leq \dim \HF_X (A,B).
    \]
    Then by \Cref{lem:dimensionidentity}, we have 
    \[
       \dim \HF_{\widehat{W}}(K,\widehat{L})\leq \dim \HF_{\widehat{W}}(K,\rho K).
    \]
    Applying $\phi$ to the pair $(K,\rho K)$ and using naturality, \eqref{eq:iso1}, and \eqref{eq:iso2}, we complete the proof.
\end{proof}

\section{Proof of rank one}\label{sec:euler}
\subsection{Propagation of rank bounds}
The doubling Smith inequality allows us to propagate rank bounds from the CIJT cutoffs $C_s$ to all positive action cutoffs $t>0$.

\begin{lemma}\label[lemma]{lem:prop}
Under the finiteness hypothesis of \cref{thm:one}, if $\dim_{\F}\HW_*^{<C_s}(W,L;\F)\le b$ along an increasing unbounded sequence of regular cutoffs $C_s$ with bounded successive gaps, then
\[
 1\le\dim_{\F}\HW_*^{<t}(W,L;\F)\le b
\]
at every positive action cutoff $t>0$.
\end{lemma}
\begin{proof}
First suppose $t$ is regular. Then so is $t/2^j$ for every $j\ge0$. By \eqref{eq:small-action-hw}, the filtered group at $t/2^j$ has rank one for sufficiently large $j$. Repeated application of \cref{thm:global-smith} proves the lower bound.

For the upper bound take a bounded interval $I$ around $t$, contained in the positive regular set. For large $k$, $2^kI$ lies beyond $C_1$ and has length greater than the gap bound, so it contains some $C_s$. The filtered groups $\HW_*^{<t}(W,L;\F)$ and $\HW_*^{<C_s/2^k}(W,L;\F)$ are isomorphic. Since $C_s$ is regular, so is $C_s/2^j$ for $0\le j\le k$. Repeated application of \cref{thm:global-smith} gives the upper bound.

For $t\in\mathcal S(\alpha,\Lambda)$, the conclusion follows from the strict sublevel convention and the local finiteness of $\mathcal S(\alpha,\Lambda)$.
\end{proof}

Combining \cref{prop:bound,lem:prop}, we obtain
\begin{equation}\label{eq:global-rank-bound}
 1\le\dim_{\F}\HW_*^{<t}(W,L;\F)\le 2r
\end{equation}
at every positive action cutoff $t>0$, under the hypotheses of \cref{prop:bound}.

\subsection{Tracking the Euler characteristic}
To compare the Euler characteristics of filtered wrapped Floer homology at different action cutoffs, we establish the invariance of local Euler characteristics under iteration shifts determined by CIJT events.

\begin{proposition}\label[proposition]{prop:sign}
Under the finiteness hypothesis of \cref{thm:one}, for any prescribed finite range $1\le l\le M$, the CIJT events $\{C_s,R_{is},m_{ijs}\}$ of \cref{thm:jump} can be chosen, still with
bounded successive cutoff gaps, so that for every prime Reeb chord
$c_{ij}$ and every $d\in\Z$,
\begin{equation}\label{eq:local-ci-jump}
 \HW^{\loc}_{d+R_{is}}(c_{ij}^{2m_{ijs}+l};\F)
 \cong \HW^{\loc}_{d}(c_{ij}^l;\F),
 \qquad 1\le l\le M .
\end{equation}
In particular, the two local Euler characteristics agree.
\end{proposition}

\begin{proof}
Let $D$ be an even common
multiple of the orders of all root-of-unity eigenvalues of the
restricted linearized return maps of the prime brake orbits. Require each
selected iteration number $K=2m_{ijs}$ to be divisible by $2Dl$ for every
$1\le l\le M$, as permitted by \hyperlink{lc:sequences}{\textup{(LC4)}} with this prescribed $M$.
Write $c=c_{ij}$, $R=R_{is}$ and let $P$ be the restricted linearized return map of its doubled prime orbit.
For each $l$ in the specified range put $k=1+K/l$. Then $k$ is odd
and $k\equiv1\pmod D$. The restricted linearized return map of $c^{2l}$ is $P^l$,
whose root-of-unity eigenvalues also have orders dividing $D$.
Thus $k$ is admissible for $P^l$.
Since $(c^l)^k=c^{K+l}$, \cref{prop:local-admissible}
identifies the local groups with degree shift
$i_{L_0}(c^{K+l})-i_{L_0}(c^l)$. All chords are isolated under
the finiteness hypothesis of \cref{thm:one}.

By \eqref{eq:forward}, this degree shift is $R$. Since $R$ is even,
the two local Euler characteristics agree.
\end{proof}

\begin{proof}[Proof of \cref{thm:one}]
For this proof write
\[
 \chi(t):=\sum_d(-1)^d\dim_{\F}\HW_d^{<t}(W,L;\F),
 \qquad e_c(l):=\chi(c^l;\F).
\]
Additivity of the window exact sequence \eqref{eq:window-les} at each action and the degree-zero constant class give the identity
\begin{equation}\label{eq:jumps}
        \chi(t)=1+\sum_c\ \sum_{0<l\A(c)<t} e_c(l)
\end{equation}
for every $t>0$ by the strict sublevel convention. The first sum runs over all prime Reeb chords.

By \eqref{eq:global-rank-bound}, $|\chi(t)|\le2r$ for all $t>0$.
Since $\chi$ is integer-valued and the strict sublevel convention with local finiteness gives its value at a spectral cutoff from a regular cutoff to its left, choose positive regular cutoffs $t_+$ and $t_-$ attaining its maximum and minimum, respectively.
Let $a_{\min}$ be the smallest positive chord action. Choose
\[
 0<\eta<\min\{1,a_{\min}/3,t_+,t_-,
 \operatorname{dist}(t_+,\mathcal S(\alpha,\Lambda)),
 \operatorname{dist}(t_-,\mathcal S(\alpha,\Lambda))\}.
\]
Choose $M$ sufficiently large so that $Ma_{\min}>\max\{t_+,t_-\}$. Thus, for each $t\in\{t_+,t_-\}$, the range $1\le l\le M$ covers all Reeb chord iterates $c^l$ with action in $(0,t)$. We then choose the CIJT events in \cref{prop:sign} for the above $\eta$ and $M$.
For each $t\in\{t_+,t_-\}$ we compare the two action windows $(0,t)$ and $(C_s,C_s+t)$.

Fix $s$ and write $C=C_s$. For each $c=c_{ij}$ put $K=2m_{ijs}$ and $\delta_c=C-K\A(c)$. By \hyperlink{lc:action}{\textup{(LC3)}}, $0<\delta_c<\eta$ and all iteration numbers at or below $K$ have action below $C$. For $l\ge1$,
\[
     \A(c^{K+l})-C=l\A(c)-\delta_c .
\]
This is positive because $\A(c)>\eta$. Moreover $l\A(c)<t+\delta_c$ exactly when $l\A(c)<t$, by the choice of $\eta$. This proves that $c^l\mapsto c^{K+l}$ pairs all Reeb chord iterates in the two windows.

By \eqref{eq:local-ci-jump}, the two iterates in each pair have the same local Euler characteristic. Summing over all matched iterates in \eqref{eq:jumps} gives
\begin{equation}\label{eq:euler-translation}
 \chi(C+t)-\chi(C)=\chi(t)-1,\qquad t\in\{t_+,t_-\}.
\end{equation}

By maximality and minimality, respectively,
\begin{equation}\label{eq:euler-extrema}
 \begin{aligned}
 &\chi(C+t_+)\le\chi(t_+)\quad\Longrightarrow\quad\chi(C)\le1,\\
 &\chi(C+t_-)\ge\chi(t_-)\quad\Longrightarrow\quad\chi(C)\ge1.
 \end{aligned}
\end{equation}
By \cref{prop:bound}, the total rank at sufficiently large selected $C$ equals $\chi(C)=1$. These cutoffs have bounded gaps. Then \cref{lem:prop} gives rank one at every positive action cutoff and finishes the proof.
\end{proof}

\begin{remark}
The maximality of $\chi(t_+)$ and the minimality of $\chi(t_-)$ are used only in \eqref{eq:euler-extrema}. In fact, for any finite set of positive regular cutoffs, the CIJT events can be chosen so that the identity \eqref{eq:euler-translation} holds simultaneously at all these cutoffs.
\end{remark}

\section{Action--index relations for visible brake orbits}\label{sec:action-index}

\subsection{Doubling and reflection for an isolated chord}
We use two local consequences of the real symmetry: reflection identifies the local homology of the two odd chord iterates, whereas doubling controls the rank and its parity for a chord and its doubled iterate. Together these properties will distinguish visible iterated brake orbits at a given action value.
Write $r(c):=\sum_j\dim_{\F}\HW^{\loc}_j(c;\F)$ for the total local rank.

The reflection isomorphism was established in \cref{lem:br-odd-reversal}. We next prove the local doubling inequality.

\begin{lemma}\label[lemma]{lem:br-local-smith}
Suppose that $c$ and its doubled Reeb chord $c^2$ are isolated. Then
\[
 r(c)\le r(c^2),\qquad r(c)\equiv r(c^2)\pmod 2 .
\]
\end{lemma}
\begin{proof}
\step{1}{Intersection models compatible with $\rho$}
Choose a $\rho$-invariant radial Hamiltonian $H=h(r)$ as in
\cref{subsubsec:local-definition} and retain the notation $\widetilde c$, $z_-$, $z_+$ and $L_c$ introduced there.
The local intersection model for $c$ is $(L_c,\widehat L)$ at $z_+$.
Using $2H$ for $c^2$ and the midpoint identification of
\cref{subsec:product-pair}, we obtain the local intersection model $(L_c,\rho L_c)$ for $c^2$ at $z_+$.

As in \cref{subsubsec:local-admissible}, use a Darboux chart about $z_+$
compatible with $\rho$, with coordinates in $L_0\oplus L_1$ and
$\rho(x,y)=(x,-y)$.
Unlike in the proof of \cref{prop:local-admissible}, we choose a $\rho$-invariant common complement and a $\rho$-invariant base, so that the involution preserves the cotangent fiber structure and allows us to express the generating function of $\rho L_c$ in terms of that of $L_c$.

Identify $L_1$ with $L_0^*$ by the symplectic pairing.
Let $Q=\pi_{L_0}(T_{z_+}L_c)$, where $\pi_{L_0}$ denotes the projection onto $L_0$ along $L_1$, and choose a complement $K$ to $Q$ in $L_0$.
For a subspace $E\subset L_0$, write
$\operatorname{Ann}(E)=\{y\in L_1:y|_E=0\}$ for its annihilator.
We have $T_{z_+}L_c\cap L_1=\operatorname{Ann}(Q)$ by the Lagrangian property of $T_{z_+}L_c$ and dimension counting.
Hence $K\oplus\operatorname{Ann}(K)$ is a $\rho$-invariant Lagrangian
subspace transverse to both $T_{z_+}L_c$ and $T_{z_+}(\rho L_c)$. Its invariant
Lagrangian complement $U=Q\oplus\operatorname{Ann}(Q)$ can be used as
the base of $T^*U$. Set $B:=\rho|_U$. Since $\rho$ is anti-symplectic and preserves both Lagrangian summands, it takes the form
\[
 \rho(u,\eta)=(Bu,-B^*\eta).
\]
Write $U=U^+\oplus U^-$, where $U^+=Q$ and $U^-=\operatorname{Ann}(Q)$ are the positive and negative eigenspaces of $B$, respectively. In these coordinates, the real Lagrangian $\widehat L$ is given by
\[
 \widehat L=\operatorname{Fix}(\rho)=0_{U^+}\times T^*_0U^-,
\]
under $T^*U=T^*U^+\times T^*U^-$, where $0_{U^+}$ denotes the zero section.

\step{2}{Local critical groups and the Smith inequality}
Write $L_c=\mathrm{Gr}(\mathrm{d}f)$ over $U$.
To compute $r(c)$, use coordinates
$(u_+,u_-)\in U^+\oplus U^-$. Put $f_+(u_+):=f(u_+,0)$.
Translation of covectors by $-\mathrm{d}(f-f_+)$ preserves $\widehat L$,
since $f-f_+$ vanishes on $U^+$. It takes the pair~$(L_c,\widehat L)$~to
\[
 \big(\mathrm{Gr}(\mathrm{d}f_+)\times 0_{U^-},\;0_{U^+}\times T^*_0U^-\big).
\]
The intersection in the second factor is transverse.
By the local graph calculation in the proof of \cref{lem:local-model}, $r(c)$ equals the total rank of the local Morse homology of $f_+$ at the origin.

To compute $r(c^2)$, observe that $B^2=\mathrm{Id}$ implies
\[
 \rho L_c=\{(Bu,-B^*\mathrm{d}f(u)):u\in U\}
 =\mathrm{Gr}(\mathrm{d}(-f\circ B)).
\]
Translation of covectors by $\mathrm{d}(f\circ B)$ takes the pair $(L_c,\rho L_c)$ to $(\mathrm{Gr}(\mathrm{d}g),0_U)$, where $g=f+f\circ B$. Similarly, $r(c^2)$ equals the total rank of the local Morse homology of $g$ at the origin.

The function $g$ is $B$-invariant and $g|_{U^+}=2f_+$. Choose an
invariant local Gromoll--Meyer pair $(N,N_-)$ for its isolated
critical point, as in \cite[Sec.~4, proof of Thm.~1.9]{CGIter}.
The fixed pair $(N^B,N_-^B)$ computes the local critical groups of $2f_+$, since the
gradient for an invariant metric restricts to the gradient on $U^+$.
The relative Smith inequality and the Euler characteristic congruence \cite[Chapter~III, Section~4]{Bredon72} give
\[
 \begin{aligned}
  \dim_{\F}H_*(N^B,N_-^B;\F)&\leq\dim_{\F}H_*(N,N_-;\F),\\
  \chi(N^B,N_-^B)&\equiv\chi(N,N_-)\pmod 2.
 \end{aligned}
\]
Since the total rank and the Euler characteristic have the same parity, and positive rescaling preserves local Morse homology, both assertions follow.
\end{proof}

\begin{proof}[Proof of \cref{lem:unique-visible}]
By \cref{thm:one}, every positive cutoff lies in a bar. Each bar has finite
length by \cref{prop:uniform-shift}, and its right endpoint is a visible
action by \eqref{eq:bar-count-degree}. Thus visible actions are unbounded.

At a visible action $T$, the structure map across $T$ is not an isomorphism. Since both groups have rank one by \cref{thm:one}, this map is zero. By \eqref{eq:window} and \eqref{eq:window-les},
\[
 \sum_{\A(c)=T}\dim_{\F}\HW_*^{\loc}(c;\F)=2.
\]
For any iterated brake orbit $\gamma^k$ at $T$, write $k=2^\ell k_0$ with
$k_0$ odd. Reflection and local doubling
(\cref{lem:br-odd-reversal,lem:br-local-smith}) give
\[
 r(c_p^k)\equiv r(c_p^{k_0})=r(c_q^{k_0})\equiv r(c_q^k)\pmod 2 .
\]
Each iterated brake orbit contributes an even total dimension. Thus exactly one is visible at each visible action.

\end{proof}

\subsection{The common ratio for visible brake orbits}\label{subsec:ratio-proof}
\begin{proof}[Proof of \cref{prop:visible-ratio}]
Under the finiteness hypothesis of \cref{thm:one}, all Reeb chords are isolated, as noted in \cref{subsec:cijt}.
By \cref{lem:unique-visible}, each visible action has a
unique visible iterated brake orbit, and hence a unique ratio.

By rank one, at a visible action one bar ends and one begins, while
every invisible action induces an isomorphism. Hence consecutive visible
actions are the endpoints of one bar. The endpoints of any bar with sufficiently large birth action
have the same ratio (Step~1 of \cref{prop:bound}).
It follows along consecutive bars that every sufficiently large visible
action has the same ratio $\sigma$.

For any visible orbit $x$, choose a Reeb chord of $x$ with nonzero
local group. \cref{lem:br-local-smith} keeps this chord visible
under every doubling. Taking $m$ large enough gives
\[
 \frac{a_x}{\Delta_x}
 =\frac{a_{x^{2^m}}}{\Delta_{x^{2^m}}}=\sigma .
\]
If $\gamma^k$ is visible for some $k\ge1$, then
$a_{\gamma^k}=k a_\gamma$ and $\Delta_{\gamma^k}=k\Delta_\gamma$,
so $a_\gamma=\sigma\Delta_\gamma$.
\end{proof}

\section{Counting brake orbits under central symmetry}\label{sec:central-count}
\begin{proof}[Proof of \cref{thm:central-count}\textup{(i)}]
Suppose that there are finitely many prime brake orbits. There are infinitely many visible action values,
since the initial rank-one class and all subsequent classes have bars
of uniformly bounded length.

\step{1}{Construct the degree map}
At each visible action $A$, \cref{lem:unique-visible} gives a
unique visible iterated brake orbit $x=\gamma^k$, and the two
Reeb chords of $x$ have total local rank two. The antipodal map
$B(z)=-z$ preserves $\alpha$ and commutes with $\rho$ and the Reeb flow.
By a naturality argument analogous to that in \cref{lem:br-odd-reversal},
it induces degree-preserving isomorphisms of the local wrapped Floer groups.
It preserves the iterated orbit $x$, by uniqueness at $A$,
and exchanges its two real points because $B$ is free on $Y$.
Thus $\gamma(t+T_\gamma/2)=-\gamma(t)$, where $T_\gamma$ is the
prime period. The local homology groups of the companion chords have equal graded ranks.
Each has rank one and both are supported in the same degree,
denoted $\deg(x)$. In particular, the local sum in
\eqref{eq:window} at $A$ has rank two in degree $\deg(x)$.

By exactness of \eqref{eq:window-les}, the rank-one structure map across a visible action must be zero. The same exact sequence gives the degrees
$\deg(x)-1$ immediately before and $\deg(x)$ immediately after it.
At an invisible action the structure map is an isomorphism.
Starting with the degree-zero disk class proves that if
$A_1<A_2<\cdots$ are the visible actions, their carrier degrees
are $1,2,\ldots$ in this order. Equivalently, with $A_0=0$, the barcode has one bar $(A_j,A_{j+1}]$ in degree $j$ for every $j\ge0$. In particular,
we obtain the bijection
\[
 \deg:\{\text{homologically visible iterated brake orbits}\}
 \longrightarrow\Z_{>0},\qquad x\longmapsto\deg(x).
\]
Moreover, $\deg(x)<\deg(y)$ whenever $a_x<a_y$.
(For a Reeb chord $c$ of a visible iterated brake orbit $x$, write $\deg(c):=\deg(x)$.)

\step{2}{Select a reference chord and a common index jump}
Choose a Reeb chord $c_0$ carrying the least visible action
$a_0=A_1$. Since $\deg(c_0)=1$ and real dynamical convexity implies
$i_{L_0}(c_0)\ge1$, the support estimate \eqref{eq:local-support}
gives
\[
 \deg(c_0)=i_{L_0}(c_0)=1.
\]
By \cref{cor:brake-index-growth}, the chord $c_0$ must be prime. List the prime brake orbits which have
at least one visible iterate by prime Reeb chords
$c_0,c_1,\ldots,c_b$, one choice of starting point on each prime
orbit, and put $a_j=\A(c_j)$. By \cref{prop:visible-ratio}
they all belong to a single action-to-mean-index ratio cluster.
The two prime Reeb chords of each prime brake orbit have the same action and mean $L_0$-index.

For $0\le j\le b$ set
\[
 s_j:=\max\bigl(\{s\in\Z_{>0}:s a_j\le a_0\}\cup\{0\}\bigr).
\]
In particular, $s_0=1$. Let $D$ be an even common multiple of the
orders of the root-of-unity eigenvalues of the restricted linearized
return maps of all prime brake orbits, and set
\begin{equation}\label{eq:central-divisibility}
 N:=2D\prod_{j=0}^{b}s_j!.
\end{equation}
Choose $\eta>0$ as required by \cref{thm:jump}, with
\[
 \eta<\min_{0\le j\le b}\bigl((s_j+1)a_j-a_0\bigr).
\]
Then $s a_j<a_0+\eta$ implies $s\le s_j$ for every $s\in\Z_{>0}$.
By \hyperlink{lc:sequences}{\textup{(LC4)}}, choose a sufficiently
large CIJT event with selected iteration numbers $K_j=2m_j\in N\Z$,
common action cutoff $C$ and common index jump $R>n$ for the visible
cluster. In particular, $K_j$ is divisible by $2Ds$ whenever
$1\le s\le s_j$. As noted after \cref{thm:jump}, $K_j$ is also the selected iteration number for the companion prime chord. Write
$\delta_j=C-K_j a_j$, so $0<\delta_j<\eta$.

\step{3}{Exclude earlier visible iterates from the CIJT interval}
The integer $K_0-1$ is odd and admissible for the restricted linearized return map
$P_0$ of $c_0^2$, by the construction of $N$ in \eqref{eq:central-divisibility}. \cref{prop:local-admissible}
both preserves visibility and gives the degree shift
\[
\begin{aligned}
 \deg(c_0^{K_0-1})
 &=\deg(c_0)+i_{L_0}(c_0^{K_0-1})-i_{L_0}(c_0)\\
 &=i_{L_0}(c_0^{K_0-1})\\
 &=R-(n-1)-i_{L_1}(c_0)-S^+_{P_0}(1)\\
 &\le R-n.
\end{aligned}
\]
The third line follows from \eqref{eq:backward}; the last
line uses real dynamical convexity and nonnegativity of splitting
numbers.

Suppose a visible iterate $c_j^k$ with $k<K_j$ has degree
strictly greater than $R-n$. Write $k=K_j-s$ with $s\ge1$.
By Step~1 and the preceding estimate, its action is strictly greater than
$\A(c_0^{K_0-1})$. In terms of the common action cutoff,
\[
 C-\delta_j-s a_j>C-\delta_0-a_0,
 \qquad s a_j<a_0+\delta_0-\delta_j<a_0+\eta.
\]
Hence $s\le s_j$ and $s a_j\le a_0$ by our choice of $\eta$.
If $j=0$, then $s=1$ by the same inequality, contradicting the estimate for $c_0^{K_0-1}$. If $j\ne0$, write
\[
 c_j^{K_j-s}=(c_j^s)^{K_j/s-1}.
\]
By the construction of $N$ in \eqref{eq:central-divisibility},
the iteration number $K_j/s-1$ is positive, odd, and congruent to $-1$
modulo $D$. All root-of-unity eigenvalues of the restricted linearized return map
of $(c_j^s)^2$ have orders dividing $D$. Thus this iteration number is
admissible for the reference chord $c_j^s$. By
\cref{prop:local-admissible}, visibility of
$c_j^{K_j-s}$ forces visibility of $c_j^s$.
If $s a_j<a_0$, this contradicts minimality of $a_0$.
If $s a_j=a_0$, it contradicts uniqueness of the visible
iterated brake orbit at $a_0$, since $j\ne0$.
This proves that every earlier visible iterate has degree at
most $R-n$.

\step{4}{Count the visible degrees}
The separation estimates \eqref{eq:sep-after} and \eqref{eq:sep-selected} imply that visible
iterates with iteration number larger than $K_j$ have degree at least
$R+1$, and that the degree of a visible selected iterate
$c_j^{K_j}$ lies in $[R-n+1,R]$. By Step~1, every degree in the CIJT interval occurs exactly once. Step~3 and \eqref{eq:sep-after} show that all $n$ degrees are carried by selected iterates. Each prime contributes at most one selected iterated brake orbit. Hence at least $n$ primes have a visible iterate, which
proves the desired lower bound.
\end{proof}

\begin{proof}[Proof of \cref{thm:central-count}\textup{(ii)}]
In the finite case, $L_0$-nondegeneracy implies that every Reeb chord is visible with one-dimensional local homology in its
$L_0$-index (see \cref{ex:local-nondegenerate}). Thus every prime and every one of its selected
iterates is visible. Step~4 of the proof of \cref{thm:central-count}\textup{(i)} gives a
bijection between these selected iterated brake orbits and the
$n$ degrees in the common index-jump interval. Consequently
there are exactly $n$ prime brake orbits. The half-period symmetry follows from \cref{thm:central-count}\textup{(i)}, since every chord is visible.
\end{proof}

\appendix
\addtocontents{toc}{\protect\setcounter{tocdepth}{1}}

\section{Domains with \texorpdfstring{$n$}{n} prime brake orbits but infinitely many closed orbits}
\label[appendix]{app:finite-brake-example}
We construct the domain in \cref{ex:finite-brake-infinite-closed}.
Fix $n\geq3$ and consider the quadratic Hamiltonian on $\C^n$
\[
 H_0(z):=\frac12\sum_{j=1}^n\omega_j|z_j|^2,
 \qquad \omega_1,\omega_2>0,\quad
 \omega_1/\omega_2\notin\mathbb Q,\quad
 \omega_3=\omega_1+\omega_2.
\]
If $n>3$, successively choose the remaining positive frequencies
so that their ratios with all previously chosen frequencies are irrational.
The unit energy hypersurface is a resonant irrational ellipsoid:
its frequencies satisfy the resonance relation
$\omega_1+\omega_2-\omega_3=0$ but have pairwise irrational ratios. The Hamiltonian flow is
\[
 z_j(t)=e^{i\omega_j t}z_j(0),\qquad j=1,\ldots,n.
\]
By the pairwise irrationality of the frequency ratios,
the only prime periodic orbits on $H_0^{-1}(1)$ are the $n$
coordinate circles, all of which are brake orbits.
On the open set where all coordinates are nonzero, write
$z_j=|z_j|e^{i\theta_j}$ and set
$\varphi:=\theta_1+\theta_2-\theta_3\pmod{2\pi}$.
Since $\theta_j(t)=\theta_j(0)+\omega_jt\pmod{2\pi}$, the resonance relation
gives $\varphi(t)=\varphi(0)$.
At a real point with all coordinates nonzero, each $\theta_j$
is either $0$ or $\pi$ modulo $2\pi$.
Hence every trajectory starting at a real point either remains in a
coordinate hyperplane $\{z_j=0\}$ of real dimension $2n-2$
or has constant resonance phase $0$ or $\pi$.
Next, we perturb $H_0$ away from these two types of trajectories
to create infinitely many periodic orbits disjoint from the real locus.

We use the action-angle coordinates $(I_j,\theta_j)$, where
$I_j:=|z_j|^2/2$. The actions $I_j$ are constant along the flow of $H_0$. Choose $I^0$ with positive
coordinates and $\sum_j\omega_j I_j^0=1$.
The set $\{I=I^0,\ \varphi=\pi/2\}$ is therefore an invariant
$(n-1)$-dimensional torus on $H_0^{-1}(1)$, with no periodic
trajectories.
Choose a smooth cutoff function $\beta(I,\varphi)$ satisfying the
following conditions:
\begin{itemize}
\item $\beta$ has compact support away from the coordinate hyperplanes
and the set $\varphi\in\{0,\pi\}$;
\item $\beta=1$ near $(I^0,\pi/2)$ and $(I^0,3\pi/2)$;
\item $\beta(I,-\varphi)=\beta(I,\varphi)=\beta(I,\varphi+\pi)$.
\end{itemize}
Extend $\beta$ by zero across the coordinate hyperplanes.
Choose positive rational frequencies $\omega'_j$ arbitrarily close to
$\omega_j$ and satisfying $\omega'_3=\omega'_1+\omega'_2$, and define
\[
 H_1:=\sum_{j=1}^n\omega'_j I_j,\qquad
 H:=(1-\beta)H_0+\beta H_1,\qquad W:=\{H\le1\}.
\]
The symmetry of $\beta$ gives $H(\bar z)=H(-z)=H(z)$.
For sufficiently small frequency changes, $W$ is a smooth compact
strictly convex domain containing the origin, by $C^2$-closeness
of $H$ to $H_0$.

By the choice of the support of $\beta$, the two Hamiltonians
agree in a neighborhood of every trajectory of $H_0$ starting
at a real point, so these trajectories are unchanged under
the perturbation. The real loci on their unit energy
hypersurfaces agree. The $n$ coordinate circles are therefore
exactly the prime brake orbits of $\partial W$. The Hamiltonians
also agree near the coordinate circles, and the pairwise irrational
frequency ratios give $L_0$-nondegeneracy of every Reeb chord iterate
(as for the irrational ellipsoid). Strict convexity implies real
dynamical convexity.

Finally, put
$I':=I^0/\bigl(\sum_j\omega'_j I_j^0\bigr)$. For sufficiently small
frequency changes, $\beta=1$ near the torus $\{I=I',\ \varphi=\pi/2\}$,
so $H=H_1$ there. Since $\sum_j\omega'_j I'_j=1$, this torus lies on
$H^{-1}(1)$. The actions are constant, the resonance relation ensures
its invariance, and the rational frequencies $\omega'_j$ ensure
that all its trajectories are periodic. The resulting effective circle action is free on this torus,
since all coordinates are nonzero and the rational frequencies can be
written as a common positive multiple of relatively prime integers.
The quotient is a torus of dimension $n-2>0$, giving infinitely many
prime closed orbits. These trajectories do not meet the real locus, since their
resonance phase is constantly equal to $\pi/2$, whereas every
real point with nonzero coordinates has resonance phase $0$ or $\pi$.
The Reeb flow has the same oriented trajectories as the
Hamiltonian flow on the regular energy hypersurface, completing
the construction.


\makeatletter
\newcommand{\aideclarationheading}{\@startsection{section}{2}%
  \z@{.5\linespacing\@plus.7\linespacing}{-.5em}%
  {\normalfont\bfseries}}
\makeatother
\aideclarationheading*{Acknowledgements}
The authors thank their PhD supervisor, Professor Duanzhi Zhang, for introducing them to research on brake orbits and for encouraging them to pursue this direction. Xiaorui Li is supported by the National Natural Science Foundation of China (Grant~No.~12601202) and the Natural Science Foundation of Shandong Province (Grant~No.~ZR2026QC1029).

\aideclarationheading*{Declaration of AI assistance}
The authors developed the initial proof strategies and subsequently used ChatGPT-6.2 Astra (OpenAI) to refine mathematical arguments and assist in manuscript preparation. The authors take full responsibility for the mathematical correctness and final content of this work.




\end{sloppypar}
\end{document}